\documentclass[11pt]{amsart}
\usepackage{amssymb, amsmath}
\usepackage{cleveref}
\usepackage{tikz}
\usepackage{placeins}
\usepackage{float}
\usetikzlibrary{arrows.meta,positioning,shapes.geometric}
\title{Malnormally Covered Groups}
\author{O. Al-Raisi}
\address{O. Al-Raisi: Department of  Mathematics,  College of Science, Sultan Qaboos University, Muscat, Oman}
\email{omartalibmiran@gmail.com}

\newtheorem{example}{Example}[section]
\newtheorem{corollary}{Corollary}[section]
\newtheorem{proposition}{Proposition}[section]

\newtheorem {theorem}{Theorem}[section]
\newtheorem{lemma}{Lemma}[section]
\newtheorem{remark}{Remark}[section]

\newtheorem{definition}{Definition}[section]

\numberwithin{equation}{section}

\newcommand{\XT}{\mathfrak{X}\mathrm{T}}
\newcommand{\CSX}{\mathrm{CS}\mathfrak{X}}
\newcommand{\CT}{\mathrm{CT}}
\newcommand{\CSA}{\mathrm{CSA}}
\newcommand{\X}{\mathfrak{X}}

\newcommand{\Pa}{\mathcal{P}}

\begin{document}

\maketitle
\begingroup
\renewcommand\thefootnote{}%
\footnotetext{This paper is part of the author's PhD research at Sultan
Qaboos University, under the supervision of Professor Mohammad Shahryari.}%
\endgroup
\begin{abstract}
We introduce \emph{malnormally covered groups} (MC-groups): groups in which every element lies in a proper malnormal subgroup. We prove that every MC-group is an equational domain and that no MC-group is locally finite. We show that $A \ast_C B$ is an MC-group when $A$ and $B$ are nontrivial involution-free groups and $C$ is a proper malnormal subgroup of both, and we give sufficient conditions for an HNN-extension to be an MC-group. 
\\ We call an MC-group \emph{partitioned} if it admits a conjugation-invariant family of proper
malnormal subgroups such that each non-identity element belongs to exactly one member. Every free product of two nontrivial groups without involutions is partitioned. A group $G$
is conjugately separated if, for some inductive class $\X$ containing all cyclic groups, $G\notin  \X$ and every maximal $\X$-subgroup of $G$ is malnormal. We construct examples showing that the
classes of partitioned MC-groups and conjugately separated groups are incomparable and
that their union is properly contained in the class of MC-groups.
\end{abstract}
\vspace{1cm}


\vspace{1cm}
\section{Introduction}
 Throughout, $a^x = x^{-1}ax$ and $H^x = x^{-1}Hx$ denote conjugates, and $[x,y] = x^{-1}y^{-1}xy$ denotes the commutator.
 A subgroup $M$ of a group $G$ is called \emph{malnormal} if $M \cap M^x = \{1\}$ for every $x \in G \setminus M$. The trivial subgroup and $G$ itself are malnormal. Every intersection of malnormal subgroups is malnormal, and a nontrivial malnormal subgroup $M$ is self-normalizing, so a proper malnormal subgroup contains no nontrivial normal subgroup of $G$.
 
A group $G$ is called \emph{conjugately separated abelian}, or a \emph{$\CSA$-group}, if every maximal abelian subgroup of $G$ is malnormal. CSA-groups arise naturally in the study of residually free groups, limit groups, the universal theory of non-abelian free groups, exponential groups, and algebraic geometry over groups (see \cite{BMR,Champ,DMR}). Every $\CSA$-group is a \emph{$\CT$-group}, that is, a group in which $[x,y]=[y,z]=1$ implies $[x,z]=1$ for all non-identity $x,y,z$. However, the converse fails: the symmetric group on three elements is a $\CT$-group that is not a $\CSA$-group.
 
\par Let $G$ be a group and $\mathbb{F}[X]$ the free group on $X=\{x_1,\dots,x_n\}$. An element $w$ of $G[X]=G*\mathbb{F}[X]$ determines the equation $w\approx1$ over $G$. For $S \subseteq G[X]$, the set
\[
V_G(S)=\{(g_1,\dots,g_n)\in G^n : w(g_1,\dots,g_n)=1 \text{ for all } w\in S\}
\]
is the \emph{algebraic set} defined by $S$. The group $G$ is an \emph{equational domain}, or simply a \emph{domain}, if for every $n\ge 1$ the union of two algebraic sets in $G^n$ is again an algebraic set. By \cite{BMR, DMR}, this holds if and only if $G$ has no \emph{zero divisors}, i.e.\ no non-identity elements $x,y$ with $[x,y^g]=1$ for all $g\in G$. Domains are central in algebraic geometry over groups, because they are exactly the groups for which the Zariski topology on $G^n$ is well-behaved. Every non-abelian $\CSA$-group is a domain \cite{BMR}.

\par A class $\X$ of groups is \emph{inductive} if it is closed under isomorphism, subgroups, and unions of ascending chains. Let $\X$ be an inductive class of groups. An \emph{$\X$-subgroup} of $G$ is a subgroup belonging to $\X$; by Zorn's lemma, every $\X$-subgroup lies in a maximal one. The group $G$ is a \emph{$\CSX$-group} if every maximal $\X$-subgroup of $G$ is malnormal, and an \emph{$\XT$-group} if the join of any two $\X$-subgroups with nontrivial intersection is an $\X$-subgroup. For $g\in G$, the \emph{$\X$-centralizer} of $g$ is
$$
C^{\X}_G(g)=\{x\in G : \langle x,g\rangle\in\X\}.
$$
For $\X$ the class of abelian groups, $\CSX$-groups are exactly the $\CSA$-groups and $\XT$-groups are exactly the $\CT$-groups. The class of $\CSX$-groups was introduced in \cite{Shah} and studied in \cite{Omar-Shah2}, where it is shown, under the assumption that $\X$ contains all cyclic groups, that every $\CSX$-group not in $\X$ is a domain, and that every finite $\CSX$-group lies in $\X$. A central question is for which inductive classes $\X$ the inclusion $\CSX\subseteq \XT$ holds. It fails in general and holds when $\X$ consists of nilpotent groups \cite{Omar-Shah2, Omar-Shah4}.
 
\par We introduce the class of \emph{malnormally covered groups}, or \emph{MC-groups}: groups in which every element lies in a proper malnormal subgroup (\Cref{def: MC-group}). This class contains all non-abelian $\CSA$-groups, as well as every $\CSX$-group not belonging to $\X$, for every inductive class $\X$ containing all cyclic groups. We show that MC-groups are infinite domains (\Cref{prop:MC is domain}, \Cref{thm: MC groups are infinite}). The class is closed under passage to nontrivial normal, subnormal and finite-index subgroups (\Cref{prop:subgroups of MC Groups}, \Cref{cor:finite-index sbgroup of MC}) 
 and under unions of ascending chains of $\CSX$-groups not all of which lie in $\X$ (\Cref{prop: union of ascending chains of CSX falls in MC}). Moreover, we show that no locally finite group is an MC-group (\Cref{thm: No locally-finite group is MC}). Consequently, for any inductive class $\X$ containing all cyclic groups, every locally finite $\CSX$-group belongs to $\X$ (\Cref{cor: A locally-finite CSX is in X}).

\par \Cref{thm: General Criterion} gives a criterion for a group acting on a tree to be an MC-group, and its consequences are the following. If $A$ and $B$ are nontrivial groups without involutions and $C$ is a proper malnormal subgroup of both, then $A\ast_CB$ is an MC-group  (\Cref{thm: amalgamated free product is MC}). In particular, every free product of two nontrivial involution-free groups is an MC-group (\Cref{cor: free product is MC}). For an HNN-extension $G=\langle H,t| t^{-1}ct=\varphi(c), c\in C\rangle$ of a group $H$ without involutions, \Cref{thm: HNN extension of MC-groups} gives sufficient conditions for $G$ to be an MC-group, namely that $C$ and $D=\varphi(C)$ be malnormal in $H$, that $C^h\cap D=\{1\}$ for all $h\in H$, and that elements of $H$ outside the conjugates of $C$ and $D$ lie in suitable malnormal subgroups of $H$. When $H$ is free, the conditions simplify considerably (\Cref{cor: HNN-extension example} and \Cref{ex: HNN-extension of MC-groups example}). The Baumslag-Solitar groups $B(m,n)$ are not MC-groups, showing that the first two conditions of \Cref{thm: HNN extension of MC-groups} cannot be dropped together, and \Cref{prop: An HNN-extension which is not an MC-group} together with the example that follows it produces an HNN-extension satisfying the first two conditions of \Cref{thm: HNN extension of MC-groups} which is not an MC-group, which shows that the third condition is not redundant either.

\par We also give infinite domains that are not MC-groups (\Cref{ex:A wreath product domain which is not MC}), and an MC-group, $G=(\mathbb{F}_2\times\mathbb {Z}_3)*\mathbb {Z}_3$, that is not a $\CSX$-group for any inductive class $\X$ containing all cyclic groups and not containing $G$ (\Cref{thm: An MC-group which is not Conjugately-Separated}). In particular, the inclusions $$\CSA^*\subset\mathfrak{CS}\subset\mathfrak{MC}\subset\mathfrak{D},$$ where $\CSA^*$, $\mathfrak{CS}$, $\mathfrak{MC}$, and $\mathfrak{D}$ are the classes of all non-abelian $\CSA$-groups, $\CSX$-groups which are not $\X$-groups for some inductive class $\X$ containing all cyclic groups, MC-groups, and (infinite) domains, respectively, are all strict.
 
To handle the question of when $\CSX\subseteq\XT$, we consider the \emph{malnormal closure} $mal_G(g)$, the intersection of all malnormal subgroups of $G$ containing $g$. We prove that in a $\CSX$-group $G$, if $1\neq g\in G$, then $mal_G(g)\subseteq C^{\X}_G(g)$ , with equality when $\X$ consists of locally nilpotent groups (\Cref{thm:mal is an X-subgroup}). This extends the inclusion $\CSX\subseteq\XT$ from classes of nilpotent groups to classes of locally nilpotent groups provided that $\X$ is an inductive class containing all cyclic groups. We prove that the inclusion $\CSX\subseteq \XT$ holds for every inductive class $\X$ for which every two-generated subgroup of a group in $\X$ satisfies the normalizer condition (\Cref{thm: CSX is inside XT assuming normalizer condition}); this allows us to prove that $\CSX\subseteq\XT$ for any inductive class of locally nilpotent groups without assuming that $\X$ contains all cyclic groups (\Cref{cor: CSX inside XT for locally-nilpotent}), for example for the Burnside variety $\mathfrak B_4$ consisting  of all groups of exponent dividing 4 (\Cref{cor: Burnside variety}). We also show that a $\CSX$-group satisfying the normalizer condition belongs to $\X$ (\Cref{thm: A CSX-group satisfying the normalizer condition belongs to X}); in particular, a nilpotent or hypercentral $\CSX$-group lies in $\X$. In Section 3, the inclusion $\CSX\subseteq \XT$ is shown to fail for an explicit inductive class of groups $\X$, namely the class of groups all of whose finitely generated subgroups are finite or cyclic (\Cref{cor: CSX does not imply XT}).

\par Finally, in Section 3 we introduce \emph{partitioned malnormally covered groups} (PMC-groups), whose non-identity elements are partitioned by a conjugation-invariant family of proper malnormal subgroups (\Cref{def: PMC-group}). If $\X$ is an inductive class of locally nilpotent groups containing all cyclic groups, every $\CSX$-group not belonging to $\X$ is a PMC-group; in particular, this holds for non-abelian $\CSA$-groups. For PMC-groups, we give a counting proof, independent of Frobenius' theorem, that no finite group is a PMC-group (\Cref{prop:There is no finite PMC-Group}). We also prove analogues of \Cref{prop:subgroups of MC Groups} and \Cref{cor:finite-index sbgroup of MC} (\Cref{prop: subgroups of PMC-groups}), and we show that free products of two nontrivial involution-free groups are PMC-groups, with an explicit PMC-structure (\Cref{thm:free product is PMC}). It follows that $(\mathbb{F}_2\times \mathbb{Z}_3)\ast\mathbb{Z}_3$ is a PMC-group that is not conjugately separated, so the class of PMC-groups is not contained in the class of conjugately separated groups. Conversely, \Cref{thm: An MC-group that is not PMC} gives a conjugately separated group $A\ast_CB$, with $A\cong B\cong \mathbb{Z}_7\rtimes \mathbb{Z}_3$ and $C\cong\mathbb{Z}_3$, which is not a PMC-group; hence, the class of conjugately separated groups is not comparable with the class of PMC-groups and the latter is a proper subclass of the class of all MC-groups. The same example shows that \Cref{thm: amalgamated free product is MC} does not extend to PMC-groups (\Cref{rem: Amalgamated free product need not be PMC}). \Cref{thm: an MC-group that is neither CS nor PMC} constructs an MC-group that is neither a PMC-group nor conjugately separated. Figure~\ref{fig:classes}, which appears at the end of Section 3, summarizes these inclusions and separations.

\section{Malnormally Covered Groups}
We begin by defining MC-groups. 
\begin{definition}\label{def: MC-group}
We say that a group $G$ is malnormally covered, or simply an MC-group, provided every element of $G$ is contained in a proper malnormal subgroup of $G$.
\end{definition}
A few remarks about the definition above are in order. First of all,  no abelian group is an MC-group as the only proper malnormal subgroup of an abelian group is the trivial subgroup; in fact, the center of an MC-group $G$ must be trivial. More generally, MC-groups are not solvable, and hence, not nilpotent because, as we shall soon prove, they are domains. Moreover, every non-abelian $\CSA$-group is an MC-group because in such a group $G$, every non-identity element $g$ belongs to the proper malnormal subgroup $C_G(g)$; of course, the neutral element belongs to the trivial subgroup which is malnormal. A similar argument shows that, for every inductive class of groups $\X$ containing all cyclic groups, a $\CSX$-group which does not belong to $\X$ is an MC-group. Finally, note that if $g$ is a non-identity element of a group $G$, and $M_g$ is a proper malnormal subgroup of $G$ containing $g$, then the entire centralizer of $g$ in $G$ is contained in $M_g$. 
Indeed, if $x\in C_G(g)$ then $x^{-1}gx=g$ so 
$$1\neq x^{-1}gx\in M_g\cap M_g^x;$$
the malnormality of $M_g$ in $G$ forces the conclusion that $x\in M_g$. We shall make frequent use of this simple fact throughout this paper. Thus, in an MC-group $G$, the centralizer of each non-identity element of $G$ is contained in a proper malnormal subgroup of $G$.
\begin{proposition}\label{prop:MC is domain}
Every MC-group is an equational domain.
\end{proposition}
\begin{proof}
Let $G$ be an MC-group and suppose for a contradiction that $G$ contains non-identity elements $x$ and $y$ such that, for all $g\in G$,  $$[x,y^g]=1.$$
Let $M_x$ be a proper malnormal subgroup of $G$ containing $x$ and note that, for all $g\in G$,
$$1\neq y^g\in M_x\cap M_x^g.$$
Because $M_x$ is malnormal in $G$ we conclude that $g\in M_x$ for all $g\in G$; that is, $G\subseteq M_x$. This is a contradiction because $M_x$ is a proper subgroup of $G$.
\end{proof}
Consequently, the class of MC-groups inherits the properties which are common to all equational domains. For example, MC-groups are not directly decomposable and, as mentioned above, no MC-group is solvable.

\par The class of MC-groups enjoys the following closure properties.
\begin{proposition}\label{prop:subgroups of MC Groups}
Let $G$ be an MC-group.
\begin{enumerate}
 
\item Every subgroup of $G$ which contains a nontrivial normal subgroup of $G$ is an MC-group. 
\item Every nontrivial normal subgroup of $G$ is an MC-group.
\item  Every nontrivial subnormal subgroup of $G$ is an MC-group.
\end{enumerate}
\end{proposition}
\begin{proof}
Let $H$ be a subgroup of an MC-group $G$ and assume that $H$ contains a nontrivial normal subgroup $N$ of $G$. Given $h\in H\setminus \{1\}$ there is a proper malnormal subgroup $M_h$ of $G$ which contains $h$. The subgroup $H\cap M_h$ of $H$ is a proper malnormal subgroup of $H$ which contains $h$. Indeed, $H\cap M_h$ is a proper subgroup of $H$ because if $H\subseteq M_h$ then $\{1\}\neq N\subseteq M_h$ which violates the malnormality of $M_h$ in $G$. The subgroup $H\cap M_h$ is malnormal in $H$ because, for all $x\in H$, if
$$\{1\}\neq (H\cap M_h)\cap(H\cap M_h)^x\leq M_h\cap M_h^x,$$
then $x\in H\cap M_h$.  This proves the first claim and the second claim is a special case of the first. The third claim follows easily from the first by an iteration.
\end{proof}
Evidently, the class of MC-groups is not subgroup-closed; indeed, every cyclic subgroup of an MC-group is not an MC-group.
Using the previous proposition, we can give an example of an infinite domain which is not an MC-group.
\begin{example}\label{ex:A wreath product domain which is not MC}
A restricted regular wreath product $$G=A\wr B=A\ltimes B^{(A)},$$ with $A$ and $B$ nontrivial groups, is not an MC-group. Indeed, if it is, then by the previous proposition, the normal subgroup $B^{(A)}$ of $G$ would be an MC-group. But this is impossible since MC-groups are domains and $B^{(A)}$ is not a domain as it is directly decomposable. On the other hand, we know that $G$ is a domain if and only if $B$ is a domain (see \cite[Theorem~1.2]{Omar-Shah3}). This shows that when $B$ is a domain and $A$ is a non-trivial group then $G=A\wr B$ is a domain that is not an MC-group. In particular, if $B$ is an infinite domain, then $G$ is an infinite domain that does not belong to the class of MC-groups.
\end{example}
\par Next, we show that MC-groups are infinite.
\begin{theorem}\label{thm: MC groups are infinite}\label{cor:finite-index sbgroup of MC}
No finite group is an MC-group. Hence, a finite-index subgroup of an MC-group is an MC-group.
\end{theorem}
\begin{proof}
Let $G$ be a finite MC-group of smallest possible order. Pick a non-identity element $x$ of $G$ and a proper malnormal subgroup $M$ of $G$ containing $x$. By the theorem of Frobenius, $G$ is a finite Frobenius group with complement $M$,
$$N=\{1\}\cup (G\setminus \bigcup _{g\in G}M^g)$$
is a normal subgroup of $G$, and $G=N\rtimes M$. By \Cref{prop:subgroups of MC Groups}, $N$ is an MC-group which is a contradiction as $|N|=|G|/|M|<|G|$. This proves the first claim.
\par Suppose $H$ is a finite-index subgroup of an MC-group $G$; let $n=[G:H]$. Then $G/\text{\text{core}}(H)$ embeds in the symmetric group on $n$ elements. But $G$ is an infinite group so the normal subgroup $\text{core}(H)$ cannot be trivial. The result follows now from Proposition 2.2 as $H$ contains the nontrivial normal subgroup $\text{core}(H)$ of $G$.
\end{proof}
We now have many more examples of domains which are not MC-groups, namely, all finite domains.
\par We know that there are no non-abelian locally finite $\CSA$-groups. More generally, it is proved in \cite{Omar-Shah2} that for any inductive class of groups $\X$ containing all cyclic groups and for which $\CSX\subseteq\XT$, every locally finite $\CSX$-group belongs to the class $\X$. Therefore, it is natural to ask the following more general question: Are there locally finite MC-groups? 
\begin{theorem}\label{thm: No locally-finite group is MC}
No locally finite group is an MC-group.
\end{theorem}
\begin{proof}
Suppose that $G$ is a locally finite MC-group. Let $g\in G\setminus\{1\}$ and $M$ a proper malnormal subgroup of $G$ containing $g$; let $x\in G\setminus M$. The subgroup $F=\langle g,x\rangle$ is finite and $H=F\cap M$ is a nontrivial proper malnormal subgroup of $F$. Therefore, $F$ is a Frobenius group with nontrivial kernel $K$ and nontrivial complement $H$. By Thompson's theorem, $K$ is nilpotent. Take $h\in H\setminus\{1\}$; it acts fixed-point-freely on $K$, so

$$X=K\rtimes \langle h\rangle$$
is a Frobenius group with kernel $K\unlhd X$ and complement $\langle h\rangle$. Note that $X$ is solvable being an extension of a nilpotent group by a cyclic group.
\par Given $k\in Z(K)\setminus\{1\}$, there is a proper malnormal subgroup $M_k$ of $G$ containing $k$. Let $L=M_k\cap X$ so that $L$ is malnormal in $X$ and $k\in L$; assume that $X\nleq L$. If $K\leq L$, take $y\in X\setminus L$. Since $K\unlhd X$, 
$$K=K^y\leq L\cap L^y=\{1\}$$
contradicting $K\neq \{1\}$. If $K\nleq L$, take $y\in K\setminus L$. As $k\in Z(K)$, 
$$k=k^y\in L\cap L^y=\{ 1\}$$
contradicting $k\neq 1$. Hence, $L=X$ and $X\leq M_k$.  Finally, pick $x'\in G\setminus M_k$ and set $F'=\langle X,x'\rangle$. Observe that $F'$ is a finite subgroup of $G$ and that $M_k\cap F'$ is a nontrivial proper malnormal subgroup of $F'$. By the theorem of Frobenius, $F'$ is a Frobenius group with complement $M_k\cap F'\supseteq X$; this contradicts the fact that no Frobenius complement contains a solvable Frobenius group (see \cite[Theorem~6.9]{Isaacs}).
\end{proof}
As mentioned earlier, for an inductive class $\X$ containing all cyclic groups, every $\CSX$-group which does not belong to $\X$ is an MC-group. Thus, the following generalization of Corollary 2.1 of \cite{Omar-Shah2} is a consequence of \Cref{thm: No locally-finite group is MC} above.

\begin{corollary}\label{cor: A locally-finite CSX is in X} Let $\X$ be an inductive class of groups containing all cyclic groups. A locally finite $\CSX$-group belongs to $\X$.   
\end{corollary}
\par An arbitrary intersection of malnormal subgroups of a given group $G$ is a malnormal subgroup of $G$. Given an element $g$ of an MC-group $G$, there could be several proper malnormal subgroups of $G$ containing $g$. The smallest of these malnormal subgroups is their intersection, denoted $mal_G(g)$, and termed the malnormal closure of $g$
in $G$.
The malnormal closure of the neutral element is, of course, the neutral subgroup. Furthermore, a group $G$ is an MC-group if and only if $mal_G(g)\neq G$ for every $g\in G$. In a non-abelian $\CSA$-group $G$, for every $g\in G\setminus\{1\}$, the malnormal closure $mal_G(g)$ is simply $C_G(g)$. This is because every malnormal subgroup of $G$ containing $g$ must contain $C_G(g)$ and $C_G(g)$ is itself a proper malnormal subgroup of $G$. The situation for $\CSX$-groups is slightly more complicated. 
\begin{theorem}\label{thm:mal is an X-subgroup}
Let $\X$ be an inductive class of groups containing all cyclic groups and $G$ be a $\CSX$-group; let $g\in G\setminus\{1\}$.
\begin{enumerate}

\item For every maximal $\X$-subgroup $M$ of $G$ containing $g$
$$mal_G(g)\subseteq M\subseteq C_G^{\X}(g).$$
Hence, $mal_G(g)$ is an $\X$-subgroup of $G$.
\item If $\X$ is a class of locally nilpotent groups then 
$$mal_G(g)=C_G^{\X}(g).$$
In particular, for each $g\in G\setminus\{1\}$, $C_G^{\X}(g)$ is an $\X$-subgroup of $G$.
\end{enumerate}
\end{theorem}
\begin{proof}
In a $\CSX$-group $G$, a maximal $\X$-subgroup $M$ of $G$ which contains $g$ is malnormal so we must have $mal_G(g)\subseteq M$. Such subgroup $M$ exists by Zorn's lemma since $\X$ contains all cyclic groups. This shows that $mal_G(g)$ is an $\X$-subgroup of $G$ when $G$ is a $\CSX$-group. Moreover, since $M$ is an $\X$-subgroup of $G$ containing $g$, we must have $\langle m,g\rangle\in \X$ for all $m\in M$; that is, $M\subseteq C_G^{\X}(g)$. This proves Part (1). To prove Part (2), it suffices to show that 
$$C^{\X}_G(g)\subseteq mal_G(g).$$
To this end, let $M$ be a malnormal subgroup of $G$ containing $g$ and observe that if $x\in C_G^{\X}(g)$ then $\langle x,g\rangle\in \X$. If $\X$ is a class of locally nilpotent groups then $\langle x,g\rangle$ is a non-trivial nilpotent group so we may choose a non-identity element $z$ from the center of $\langle x,g\rangle$. As noted earlier, if a malnormal subgroup $M$ of $G$ contains a non-identity element $g$ of $G$, then it must contain $C_G(g)$. In particular, $z\in M$. But $z$ commutes with $x$ so
$$1\neq z^x\in M\cap M^x .$$
Because $M$ is malnormal in $G$, we conclude that $x\in M$. Since $M$ was an arbitrary malnormal subgroup of $G$ containing $g$, we obtain the desired conclusion that
$C_G^{\X}(g)\subseteq mal_G(g)$. 
\end{proof}
A corollary to \Cref{{thm:mal is an X-subgroup}} is important in the theory of $\CSX$-groups and $\XT$-groups developed in \cite{Omar-Shah2}, \cite{Omar-Shah5}, and \cite{Shah}. An important question in this theory is this: for which inductive classes of groups $\X$ do we have $\CSX\subseteq \XT$? In \cite{Omar-Shah2}, it is proved that the inclusion $\CSX\subseteq \XT$ holds for every inductive class of nilpotent groups that contains all cyclic groups. \Cref{{thm:mal is an X-subgroup}} allows us to generalize this result. Indeed, we now know that for an inductive class $\X$ of locally nilpotent groups containing all cyclic groups, if $G$ is $\CSX$ and $g\in G\setminus\{1\}$, then $$C_G^{\X}(g)=mal_G(g)$$
and $mal_G(g)$ is an $\X$-subgroup of $G$. This means that the generalized centralizers $C_G^{\X}(g)$, $g\in G\setminus\{1\}$, are all $\X$-subgroups of $G$. By Proposition 1.1 of \cite{Omar-Shah2}, this is sufficient to conclude that $G$ is an $\XT$-group. In other words, for an inductive class $\X$ of locally nilpotent groups containing all cyclic groups, the inclusion $\CSX\subseteq\XT$ holds. It turns out that the assumption that $\X$ contains all cyclic groups can be dropped here. In other words, for any inductive class $\X$ of locally nilpotent groups, the inclusion $\CSX\subseteq \XT$ holds.
This result allows us to obtain an example of a variety of groups $\X$, not containing all cyclic groups and the elements of which are not all nilpotent, for which the inclusion $\CSX\subseteq \XT$ holds (see \Cref{cor: Burnside variety}). We record the fact that $\CSX\subseteq \XT$ for an inductive class $\X$ of locally nilpotent groups as a corollary to \Cref{thm: CSX is inside XT assuming normalizer condition} below.

\par Recall that a group $G$ is said to satisfy the normalizer condition if no proper subgroup of $G$ is self-normalizing. 
\begin{theorem}\label{thm: CSX is inside XT assuming normalizer condition}
Let $\X$ be an inductive class of groups. Assume that for each group $G$ in $\X$, every two-generated subgroup of $G$ satisfies the normalizer condition. Then $\CSX \subseteq \XT$.
\end{theorem}
\begin{proof}
Let $G$ be a $CS\mathfrak{X}$-group; let $A$ and $B$ be $\mathfrak{X}$-subgroups of $G$ and assume that $A\cap B\neq \{1\}$, say $1\neq x\in A\cap B$. Let $M$ be a maximal $\mathfrak{X}$-subgroup of $G$ containing $A$ and suppose for a contradiction that $B$ is not a subset of $M$; pick $y\in B\setminus M$. By hypothesis, $C=\langle x,y\rangle\leq B$ satisfies the normalizer condition  because $B\in \mathfrak{X}$. Now, $C\cap M$ is a proper subgroup of $C$ which implies that there is an element $z\in N_{C}(C\cap M)\setminus (C\cap M)$.
Note that $1\neq x\in C\cap M$ so 
$$\{1\}\neq (C\cap M)^z=C\cap M\subseteq M\cap M^z.$$
Because $M$ is malnormal, we must have $z\in M$. But $z\in C$ as well so $z\in C\cap M$; a contradiction. Thus, $B\leq M$, and $\langle A,B\rangle$ is an $\X$-subgroup of $G$ being a subgroup of $M\in \X$.
\end{proof}
If $\X$ is an inductive class of locally nilpotent groups, then every two-generated subgroup of a group in $\X$ is nilpotent, and hence, satisfies the normalizer condition. As a result, we obtain the following  consequence of \Cref{thm: CSX is inside XT assuming normalizer condition}.
\begin{corollary}\label{cor: CSX inside XT for locally-nilpotent}
For every inductive class $\mathfrak{X}$ of locally nilpotent groups, the inclusion 
$CS\mathfrak{X}\subseteq \mathfrak{X}T$
holds. 
\end{corollary}

The Burnside variety $\mathfrak{B}_4$ does not contain all cyclic groups and is not a variety of nilpotent groups but it is a variety of locally nilpotent groups. Indeed, this follows from Sanov's theorem which states that every finitely generated group of exponent 4 is finite (hence, a finite 2-group, hence nilpotent) \cite{Sanov}. Therefore, we have the following.
\begin{corollary}\label{cor: Burnside variety}
$CS\mathfrak{B}_4\subseteq\mathfrak{B}_4T$.
\end{corollary}
It is perhaps worth noting that the idea behind the proof of \Cref{thm: CSX is inside XT assuming normalizer condition} can be used to deduce the following.
\begin{theorem}\label{thm: A CSX-group satisfying the normalizer condition belongs to X}
Let $\mathfrak{X}$ be an inductive class of groups containing all cyclic groups. If a group $G$ is $CS\mathfrak{X}$ and satisfies the normalizer condition then $G\in \mathfrak{X}$. In particular, a $CS\mathfrak{X}$-group that is nilpotent or hypercentral belongs to $\mathfrak{X}$.
\end{theorem}
\begin{proof}
If $G$ is the neutral group then $G\in \X$ and we are done so we may assume that $G$ contains a non-identity element. Suppose $G$ is $CS\mathfrak{X}$ and let $g\in G\setminus\{1\}$. By our assumption on $\mathfrak{X}$, the subgroup $\langle g\rangle$ belongs to $\mathfrak{X}$ so we may consider a maximal $\mathfrak{X}$-subgroup $M$ of $G$ containing $g$. If $M$ is a proper subgroup of $G$ then $M< N_G(M)$ so we may pick an element $x\in N_G(M)\setminus M$. But then
$M=M\cap M^{x}$ which contradicts the malnormality of $M$. Therefore, $G=M$, and so, $G\in \mathfrak{X}$. 
\end{proof}

In the following example, we show that the inclusion
$$mal_G(g)\subseteq C^{\X}_G(g)$$
can be strict when the inductive class $\X$ is not a class of locally nilpotent groups.
\begin{example}
Let $\X$ be the variety of metabelian groups; in \cite{Omar-Shah4} it is shown that the inclusion $\CSX\subseteq\XT$ fails to hold. We claim that if $G$ is a group in $\CSX$ but not in $\XT$, then $G$ contains a non-identity element $g$ for which the inclusion 
$$mal_G(g)\subseteq C_G^{\X}(g)$$
is strict. Indeed, since $G$ is not an $\XT$-group, there must be an element $g_0\in G\setminus\{1\}$ for which $C^{\X}_G(g_0)$ is not an $\X$-subgroup of $G$ (by Proposition 1.1 of \cite{Omar-Shah2}). On the other hand, \Cref{thm:mal is an X-subgroup} above shows that, $mal_G(g_0)$ is an $\X$-subgroup of $G$ so it is impossible to have $mal_G(g_0)=C^{\X}_G(g_0)$.
\end{example}

\begin{lemma}\label{lem: mal(g) is the union}
Let $G_1\leq G_2\leq G_3\leq \cdots$ be an ascending chain of groups, $G$ be the union of this chain, and $g\in G_{k_0}$ for some positive integer $k_0$. Then,
$mal_{G_k}(g)\leq mal_{G_{k+1}}(g)$ for all $k\geq k_0$ and
$$mal_{G}(g)=\bigcup_{k\geq k0}mal_{G_k}(g).$$
\end{lemma}
\begin{proof}
For every $k\geq k_0$, if $M_g$ is a malnormal subgroup of $G_{k+1}$ containing $g$ then $M_g\cap G_k$ is a malnormal subgroup of $G_k$ containing $g$. This shows that $mal_{G_k}(g)\leq mal_{G_{k+1}}(g)$ for all $k\geq k_0$. Repeating the same argument with $G_{k+1}$ replaced by $G$ yields $mal_{G_k}(g)\leq mal_{G}(g)$ for all $k\geq k_0$ which shows that 
$$\bigcup_{k\geq k0}mal_{G_k}(g)\leq mal_G(g).$$
To establish the reverse inclusion, it suffices to prove that the union 
$$U=\bigcup_{k\geq k0}mal_{G_k}(g)$$
is itself a malnormal subgroup of $G$ (which contains $g$). To this end, suppose that $x$ is an element of $G$ and suppose that 
$$\{1\}\neq U\cap U^x=(\bigcup_{k\geq k0}mal_{G_k}(g))\cap (\bigcup_{k\geq k0}mal_{G_k}(g))^x$$$$=\bigcup_{k\geq k0}(mal_{G_k}(g)\cap (mal_{G_k}(g))^x).$$
Since both $(mal_{G_k}(g))_{k\geq k_0}$ and $(G_k)_{k\geq k_0}$ are ascending chains of subgroups of $G$ with the union of the latter being $G$, we can choose an integer $k$ large enough so that $x \in G_k$ and $mal_{G_k}(g)\cap(mal_{G_k}(g))^x\neq\{1\}$. But $mal_{G_k}(g)$ is malnormal in $G_k$ so  
$$x\in mal_{G_k}(g)\subseteq U$$
which completes the proof.
\end{proof}
As a result, we have the following.
\begin{corollary}
Let $G_1\leq G_2\leq G_3\leq \cdots$ be an ascending chain of groups and $G$ be the union of this ascending chain. Then $G$ is an MC-group if and only if, for every $g\in G$, say $g\in G_{k_0}$, the union
$$\bigcup_{k\geq k_0}mal_{G_k}(g)$$
is not equal to $G$.
\end{corollary}
In \cite{Omar-Shah2}, it is proved that the class of $\CSX$-groups is inductive under the assumption that $\CSX\subseteq \XT$. Without assuming that $\CSX\subseteq \XT$, we can conclude that the union of an ascending chain of $\CSX$-groups, not all of which belong to $\X$, is an MC-group.

\begin{proposition}\label{prop: union of ascending chains of CSX falls in MC}
    Let $\X$ be an inductive class of groups containing all cyclic groups and let $G_1\leq G_2\leq G_3\leq \cdots$ be an ascending chain of $\CSX$-groups. If one of the elements of this chain does not belong to $\X$, then the union $G$ of this ascending chain is an MC-group.
\end{proposition}
\begin{proof}
Since not all of the elements of the chain $$G_1\leq G_2\leq G_3\leq \cdots$$  belong to $\X$, the union $G$ of this chain does not belong to $\X$. Let $g$ be an element of $G$ so that $g\in G_{k_0}$ for some positive integer $k_0$. By \Cref{thm:mal is an X-subgroup}, each of the groups $mal_{G_{k}}(g)$, for $k\geq k_0$, is an $\X$-subgroup of $G$ and, by \Cref{{lem: mal(g) is the union}}, 
$$mal_G(g)=\bigcup_{k\geq k_0}mal_{G_k}(g).$$
In particular, $mal_G(g)$ is an $\X$-subgroup of $G$ so it must be a proper subgroup of $G$ and we are done.
\end{proof}
Our next task is to show that, under some condition, an amalgamated free product of two nontrivial involution-free groups is an MC-group. To set the stage for this result, we establish a few needed results.
\par When a group $G$ acts on a tree $T$ without inversions, the action may or may not enjoy the following property:
\begin{center}(P) \emph{The pointwise stabilizer of every path of length 2 is trivial.}
\end{center}
Since a path of length 2 is a pair of distinct edges with a common vertex, and any two distinct edges of a tree lie in a common path of length at least 2, (P) is equivalent to: \emph{an element fixing two distinct edges is trivial.} Indeed, if an element fixes two distinct edges, then (there being no inversions) it fixes their endpoints, hence it fixes pointwise the unique geodesic joining the two farthest of these endpoints; this geodesic has length at least 2.
\par Recall that an element of $G$ is \emph{elliptic} if it fixes a vertex of $T$, and \emph{hyperbolic} otherwise. A hyperbolic element $h$ acts as a nontrivial translation on a unique line $L_h$ of $T$, called its \emph{axis}. 
\begin{lemma}\label{lem: centralizers of hyperbolic elements are infinite cyclic}\label{lem:stab are malnormal under P}
Suppose a group $G$ acts on a tree $T$ without inversions and that this action satisfies (P). Then:
\begin{enumerate}
   
    \item For every edge $e$ of $T$, the stabilizer $\text{Stab}_G(e)$ is malnormal in $G$.
    \item Suppose $G$ has no involutions and let $h\in G$ be hyperbolic. Then $M=C_G(h)$ is an infinite cyclic group which is malnormal in $G$.
\end{enumerate}
\end{lemma}
\begin{proof}
Let $y\in G$ and suppose that $$\{1\}\neq \text{Stab}_G(e)\cap \text{Stab}_G(e)^y= \text{Stab}_G(e)\cap \text{Stab}_G(y^{-1}e).$$
Then, by (P), the edges $y^{-1}e$ and $e$ are not distinct. That is, $y^{-1}e=e$ so $y\in \text{Stab(e)}$. This proves the first part.
\par Now, assume that $G$ has no involution, let $L=L_h$ be the axis of $h$, and note that if $z\in C_G(h)$ then 
$L_h=L{zhz^{-1}}=zL_h$. This leads us to consider the following subgroup of $G$ containing $C_G(h)$: $S=\{g\in G:gL=L\}$. Each $g\in S$ acts on $L$ by an automorphism. Let $\rho:S\to Aut(L)\cong \mathbb{Z}\rtimes \mathbb{Z}_2$ be the induced action. An element in the kernel of $\rho$ fixes $L$ pointwise so $\rho$ is injective by (P). Moreover, $\rho(S)$ contains no reflections because $G$ has no involutions. Accordingly, $\rho(S)$ consists entirely of translations so it is a nontrivial subgroup of $\mathbb{Z}$, that is, $S\cong \rho(S)$ is an infinite cyclic group. 
We already argued that the inclusion $C_G(h)\subseteq S$ holds. The reverse inclusion holds as well because $S$ is an abelian group which contains $h$ so it must be contained in $C_G(h)$. Therefore, 
$$C_G(h)=S\cong\mathbb{Z}.$$
\par It remains to prove that $M=C_G(h)=\langle r \rangle$ is malnormal in $G$. Since $\rho(r)$ is a nontrivial translation, every nontrivial element of $M$ is hyperbolic with axis $L$. Suppose that, for some  $x\in G$, $M\cap M^x\neq\{1\}$ so that there exist nonzero integers $m$ and $n$ with $$x^{-1}r^nx=r^m.$$
Then the axes of $r^m$ and $x^{-1}r^nx$ are $L$ and $x^{-1}L$, respectively, so $x^{-1}L=L$ and $x\in S=M$.
\end{proof}
\begin{theorem}\label{thm: General Criterion}
Let $G$ be a non-abelian group without involutions acting without inversions on a tree $T$, such that 
\begin{enumerate}
    \item property (P) holds;
    \item every edge stabilizer is a proper subgroup of $G$;
    \item every element of $G$ that fixes exactly one vertex of $T$ lies in a proper malnormal subgroup of $G$.
\end{enumerate}
Then $G$ is an MC-group.
\end{theorem}
\begin{proof}
Let $g\in G$. If $g=1$ then $g$ lies in the trivial subgroup which is a proper malnormal subgroup of $G$. Suppose that $g\neq 1$ and consider the following cases:
\par \emph{Case i}. If $g$ is elliptic then $g$ fixes at least one vertex. By (3), if it fixes exactly one vertex then we are done. Assume that $g$ fixes at least two vertices (hence, it fixes pointwise the geodesic joining them) so that $g$ fixes an edge $e$: $g\in \text{Stab}_G(e)$. By \Cref{lem:stab are malnormal under P} and (2), $\text{Stab}_G(e)$ is a proper malnormal subgroup of $G$ containing $g$.
\par \emph{Case ii}. If $g$ is hyperbolic, then by \Cref{lem: centralizers of hyperbolic elements are infinite cyclic}, $C_G(g)$ is malnormal and contains $g$. It is abelian and $G$ is not so $C_G(g)\neq G$.
\end{proof}
Given an amalgamated free product $G=A\ast_CB$, the Bass-Serre tree $T$ of $G$ is defined as follows. The set of vertices is the collection of left cosets of $A$ and $B$:
$$V(T)=G/A\cup G/B;$$
the set of edges is 
$$E(T)=G/C$$
where the edge $gC$ joins the vertices $gA$ and $gB$. The group $G$ acts on $T$ by left multiplication and the vertex and edge stabilizers are as follows:
$$\text{Stab}_G(gA)=gAg^{-1}, \hspace{0.1cm} \text{Stab}_G(gB)=gBg^{-1},\hspace{0.1cm}  \text{Stab}_G(gC)=gCg^{-1}.$$
That this graph is a tree, is a known fact from Bass-Serre theory \cite{Dicks, Serre}. 
\begin{figure}[ht]\label{fig: Amalgam}
\centering
\begin{tikzpicture}[
  vA/.style={circle,draw,thick,minimum size=9mm,inner sep=1pt},
  vB/.style={rectangle,draw,thick,minimum size=8mm,inner sep=2pt},
  stab/.style={font=\scriptsize,text=gray!60!black},
  edgelab/.style={font=\small,fill=white,inner sep=1.5pt},
  ed/.style={thick}
]
\node[vA] (A)   at (0,0)       {$A$};
\node[vB] (B)   at (4.6,0)     {$B$};
\node[vB] (aB)  at (-3.6,1.6)  {$aB$};
\node[vB] (a2B) at (-3.6,-1.6) {$a'B$};
\node[vA] (bA)  at (8.2,1.3)   {$bA$};
\node[vA] (b2A) at (8.2,-1.3)  {$b'A$};
\draw[ed] (A) -- (B)   node[edgelab,midway] {$C$};
\draw[ed] (A) -- (aB)  node[edgelab,midway] {$aC$};
\draw[ed] (A) -- (a2B) node[edgelab,midway] {$a'C$};
\draw[ed] (B) -- (bA)  node[edgelab,midway] {$bC$};
\draw[ed] (B) -- (b2A) node[edgelab,midway] {$b'C$};
\foreach \v/\dx/\dy in {aB/-1.1/0.6, aB/-1.1/-0.2, a2B/-1.1/0.2, a2B/-1.1/-0.6,
                        bA/1.1/0.6, bA/1.1/-0.2, b2A/1.1/0.2, b2A/1.1/-0.6}
  \draw[dotted,thick] (\v) -- ++(\dx,\dy);
\node[stab,below=3mm of A]   {$\mathrm{Stab}(v_A)=A$};
\node[stab,below=3mm of B]   {$\mathrm{Stab}(v_B)=B$};
\node[stab,above=3mm of aB]  {$aBa^{-1}$};
\node[stab,below=3mm of a2B] {$a'B{a'}^{-1}$};
\node[stab,above=3mm of bA]  {$bAb^{-1}$};
\node[stab,below=3mm of b2A] {$b'A{b'}^{-1}$};
\draw[very thick,gray!70,opacity=0.6,line cap=round] (aB) -- (A) -- (a2B);
\node[stab,align=center] at (-2.6,0) {pointwise stabilizer\\$a(C\cap C^{w})a^{-1}$};
\end{tikzpicture}
\caption{The Bass--Serre tree of $G=A\ast_C B$ near the base edge $C$ joining
$v_A=A$ (circles are cosets of $A$) and $v_B=B$ (squares are cosets of $B$).
The edges at $v_A$ are the cosets $aC$ with $a\in A$, those at $v_B$ are the
cosets $bC$ with $b\in B$. The stabilizer of the edge $gC$ is $gCg^{-1}$. The
highlighted path of length $2$ through $v_A$ is fixed pointwise by
$a(C\cap C^{w})a^{-1}$, where $w=a'^{-1}a$.}
\label{fig:amalgam}
\end{figure}
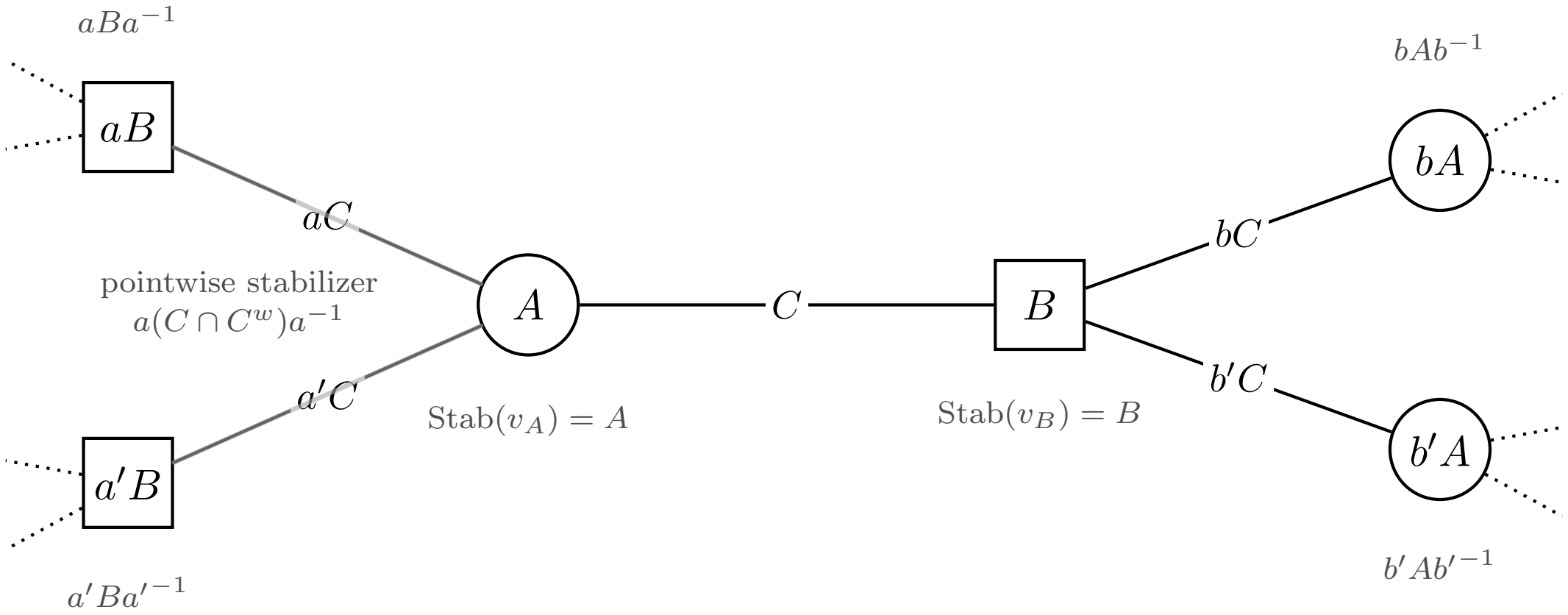
\par Using \Cref{thm: General Criterion}, we prove the following result.
\begin{theorem}\label{thm: amalgamated free product is MC}
If $A$ and $B$ are nontrivial groups containing no involutions, and $C$ is a proper malnormal subgroup of both $A$ and $B$, then the amalgamated free product $A\ast_C B$ is an MC-group.
\end{theorem}
\begin{proof}
The non-abelian group $G=A\ast_CB$ acts on the Bass-Serre tree $T$ of $G$ described above and this action preserves the partition of vertices into two types so it is without inversions. We write $v_A=A$ and $v_B=B$ for the base vertices joined by the edge $C$. The edges at $v_A$ are the cosets $aC$, where $a\in A$, and those at $v_B$ are the cosets $bC$, where $b\in B$. 
\par An involution in $G$ would generate a finite subgroup of $G$ and such subgroup acting on a tree without inversion fixes a vertex. But an element fixing a vertex lies in a vertex stabilizer which is either a conjugate of $A$ or a conjugate of $B$ and neither contains an involution. This shows that $G$ contains no involutions.
\par We claim that this action satisfies property (P). To see this, suppose that $g\in G$ stabilizes a path $u$ of length 2 pointwise. The middle vertex of $u$ is $g_uv_A$ or $g_uv_B$ for some $g_u\in G$; translating by $g_u^{-1}$, we may assume that this middle vertex is $v_A$ or $v_B$. At $v_A$, two distinct edges are of the form $aC$ and $a'C$ where $a$ and $a'$ are  elements of $A$ with $aC\neq a'C$. Now, $g\in \text{Stab}_G(aC)\cap \text{Stab}_G(a'C)$ so 
$$g\in aCa^{-1}\cap a'Ca'^{-1}= a(C\cap C^w)a^{-1},$$
where $w=a'^{-1}a\in A\setminus C$ (see \Cref{fig:amalgam}). Because $C$ is malnormal in $A$, it follows that $g=1$. The case of $v_B$ is identical using malnormality of $C$ in $B$ and this shows that this action satisfies property (P).
\par It remains to establish Conditions (2) and (3) of \Cref{thm: General Criterion}. An element of $G$ that fixes exactly one vertex of $T$ lies in the stabilizer of that vertex which is a conjugate of $A$ or of $B$. We claim that all conjugates of the subgroups $A$ and $B$ are proper malnormal subgroups of $G$. Indeed, if $A=G$, then $B\leq A$ so $B=B\cap A=C$, contrary to our hypothesis. Hence, $A\neq G$, and likewise, $B\neq G$. This shows that all conjugates of $A$ and of $B$ are proper subgroups of $G$, and accordingly, all edge stabilizers (the conjugates of $C$) are proper subgroups of $G$. To see that $A$ is malnormal in $G$, let $x\in G\setminus A$. Then 
$$A\cap A^x=\text{Stab}_G(v_A)\cap \text{Stab}_G(x^{-1}v_A)=\{1\}$$
by (P). Indeed, $v_A$ and $x^{-1}v_A $ are two distinct vertices of the same type, so the distance between them is even and positive. The same argument works for $B$. Therefore, all conjugates of $A$ and of $B$ are proper malnormal subgroups of $G$.  It follows from \Cref{thm: General Criterion} that $G$ is an MC-group.
\end{proof}
As a result, we have the following:
\begin{corollary}\label{cor: free product is MC}
If $A$ and $B$ are nontrivial groups containing no involutions, then the free product $A\ast B$ is an MC-group.    
\end{corollary}
 We provide an illustration of this result in the proof of \Cref{thm: An MC-group which is not Conjugately-Separated} below.

Another consequence of \Cref{thm: General Criterion} is  \Cref{thm: HNN extension of MC-groups} below.
Before stating the theorem, we review the Bass-Serre tree of an HNN-extension. 
Let $H$ be a group and $C$ and $D$ be subgroups of $H$; let $\varphi:C\to D$ be an isomorphism. The HNN-extension is 
$$G=\langle H,t | t^{-1}ct=\varphi(c) , c\in C\rangle.$$
The Bass-Serre tree of the HNN-extension $G$ is the graph $T$ with 
$$V(T)=G/H, \hspace{0.2cm} E(T)=G/C, \hspace{0.2cm} \text{the edge } gC \text{ joins }gH\text{ and } gtH.  $$
The edges are oriented from $gH$ to $gtH$. It is a well-known fact that $T$ is a tree \cite{Dicks, Serre}. The group $G$ acts on the tree $T$ by left multiplication and the stabilizers are as follows:
$$\text{Stab}_G(gH)=gHg^{-1}\text{  and  } \text{Stab}_G(gC)=gCg^{-1}.$$
The action of $G$ preserves the orientation so this action has no inversions. Let $v_0=H$ and observe that there are two kinds of edges at $v_0$:
\begin{itemize}
    \item \emph{Outgoing edges} $hC$, with $h\in H$, going from $H$ to $htH$. The stabilizer of such an edge is $hCh^{-1}$ ($H$-conjugate of $C$).
    \item \emph{Incoming edges} $ht^{-1}C$, going from $ht^{-1}H$ to $H$. Two incoming edges $ht^{-1}C$ and $h't^{-1}C$ coincide if and only if $h'^{-1}h\in t^{-1}Ct=D$. The stabilizer of such an edge is $h(t^{-1}Ct)h^{-1}=hDh^{-1}$ ($H$-conjugate of $D$).
\end{itemize}
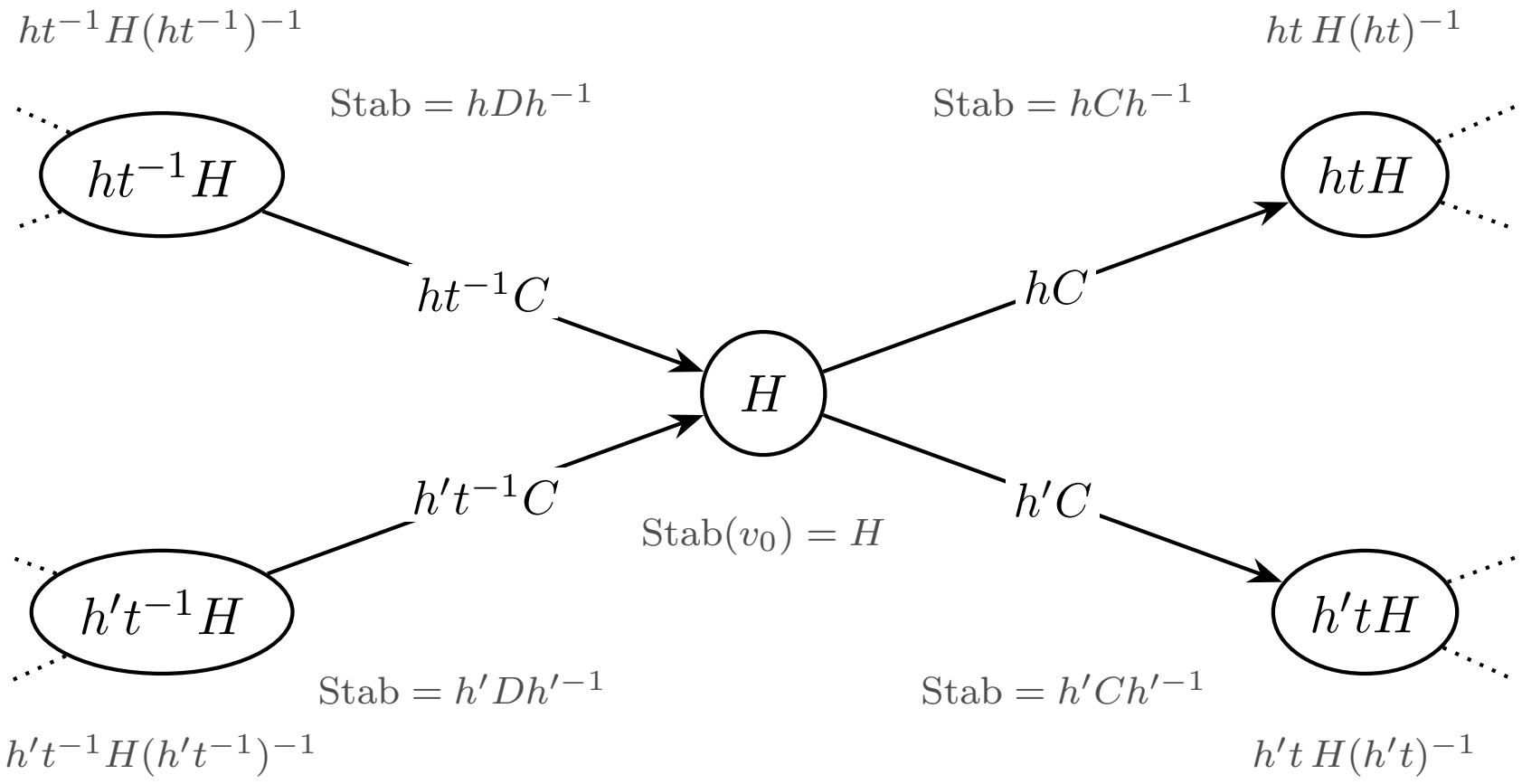
\begin{figure}[ht]
\centering
\begin{tikzpicture}[
  v/.style={ellipse,draw,thick,minimum width=9mm,minimum height=9mm,inner sep=2pt},
  stab/.style={font=\scriptsize,text=gray!60!black},
  edgelab/.style={font=\small,fill=white,inner sep=1.5pt},
  ed/.style={thick,-{Stealth[length=2.5mm]}}
]
\node[v] (v0) at (0,0)       {$H$};
\node[v] (o1) at (4.4,1.6)   {$htH$};
\node[v] (o2) at (4.4,-1.6)  {$h'tH$};
\node[v] (i1) at (-4.4,1.6)  {$ht^{-1}H$};
\node[v] (i2) at (-4.4,-1.6) {$h't^{-1}H$};
\draw[ed] (v0) -- (o1) node[edgelab,midway] {$hC$};
\draw[ed] (v0) -- (o2) node[edgelab,midway] {$h'C$};
\draw[ed] (i1) -- (v0) node[edgelab,midway] {$ht^{-1}C$};
\draw[ed] (i2) -- (v0) node[edgelab,midway] {$h't^{-1}C$};
\foreach \v/\dx/\dy in {o1/1.1/0.5, o1/1.1/-0.4, o2/1.1/0.4, o2/1.1/-0.5,
                        i1/-1.1/0.5, i1/-1.1/-0.4, i2/-1.1/0.4, i2/-1.1/-0.5}
  \draw[dotted,thick] (\v) -- ++(\dx,\dy);
\node[stab,below=3mm of v0] {$\mathrm{Stab}(v_0)=H$};
\node[stab,above=3mm of o1] {$ht\,H(ht)^{-1}$};
\node[stab,below=3mm of o2] {$h't\,H(h't)^{-1}$};
\node[stab,above=3mm of i1] {$ht^{-1}H(ht^{-1})^{-1}$};
\node[stab,below=3mm of i2] {$h't^{-1}H(h't^{-1})^{-1}$};
\node[stab] at (2.2,2.15)   {$\mathrm{Stab}=hCh^{-1}$};
\node[stab] at (2.2,-2.15)  {$\mathrm{Stab}=h'Ch'^{-1}$};
\node[stab] at (-2.2,2.15)  {$\mathrm{Stab}=hDh^{-1}$};
\node[stab] at (-2.2,-2.15) {$\mathrm{Stab}=h'Dh'^{-1}$};
\end{tikzpicture}
\caption{The Bass--Serre tree of
$G=\langle H,t\mid t^{-1}ct=\varphi(c),\,c\in C\rangle$ near $v_0=H$. The edge
$gC$ is oriented from $gH$ to $gtH$. The outgoing edges at $v_0$ are $hC$ with
$h\in H$, with stabilizer $hCh^{-1}$; the incoming edges are $ht^{-1}C$ with
$h\in H$, with stabilizer $hDh^{-1}$.}
\label{fig:hnn}
\end{figure}
\begin{theorem}\label{thm: HNN extension of MC-groups}
Let $H$ be a nontrivial group without involutions, $C$ and $D$ be subgroups of $H$, $\varphi:C\to D$ be an isomorphism, and 
$$G=\langle H,t | t^{-1}ct=\varphi(c) , c\in C\rangle.$$
Assume:
\begin{enumerate}
    \item both $C$ and $D$ are malnormal in $H$;
    \item $C^h\cap D=\{1\}$ for every $h\in H$;
    \item every $g\in H\setminus \bigcup_{h\in H}(C^h\cup D^h)$ lies in a malnormal subgroup $M$ of $H$ satisfying $M\cap C^h=M\cap D^h=\{1\}$ for all $h\in H$.
\end{enumerate}
Then $G$ is an MC-group.
\end{theorem}
\begin{proof}
It suffices to prove that the action of $G$ on the Bass-Serre tree $T$ satisfies the conditions of \Cref{thm: General Criterion}. 
\par The group $G$ is not abelian for if it is then $c=t^{-1}ct=\varphi(c)$ for all $c\in C$ which implies that $\varphi$ is the identity map and $C=D$. By the second assumption with $h=1$, we have $C\cap D=\{1\}$, so $C=D=\{1\}$ and $G=H\ast \mathbb{Z}$ which is non-abelian because $H\neq\{1\}$. This is a contradiction. Furthermore, an involution is elliptic so it lies in a vertex stabilizer which is a conjugate of $H$. But $H$ has no involution by hypothesis so $G$ is involution-free. 
\par Note that edge stabilizers are proper subgroups of $G$ since $gCg^{-1}\leq gHg^{-1}\neq G$. 
\par To see that property (P) holds, we examine pairs of distinct edges at $v_0$ (this is sufficient to prove the general case by translation). Consider the following cases (see \Cref{fig:hnn} above):
\par\emph{Case i}. Suppose the distinct edges are outgoing edges $hC$ and $h'C$. The common stabilizer is 
$$hCh^{-1}\cap h'Ch'^{-1}=h(C\cap uCu^{-1})h^{-1}$$
with $u=h^{-1}h'\in H\setminus C$. Because $C$ is assumed to be malnormal in $H$, this common stabilizer is trivial. If the distinct edges are incoming edges then the same argument works with $C$ replaced by $D$.
\par \emph{Case ii}. Suppose that one edge is outgoing, say $hC$, and the other, say $h'(t^{-1}C)$, is incoming. In this case, the common stabilizer is
$$hCh^{-1}\cap h'Dh'^{-1}=h(C\cap uDu^{-1})h^{-1}$$
with $u=h^{-1}h'\in H$. Since $C\cap D^{u^{-1}}=(C^u\cap D)^{u^{-1}}$, this common stabilizer is trivial by the second assumption in the statement of the theorem.
\par Finally, suppose that $g\in G$ fixes exactly one vertex $xv_0$ of $T$. Replacing $g$ by $x^{-1}gx$, and using the fact that conjugates of proper malnormal subgroups are proper malnormal subgroups, we may assume that the set of vertices of $T$ fixed by $g$ is $\{v_0\}$. Then $g\in H$ and $g$ fixes no edge so
$$g\in H\setminus \bigcup_{h\in H}(C^h\cup D^h).$$
Let $M\leq H$ be a malnormal subgroup of $H$ containing $g$ and satisfying $M\cap C^h=M\cap D^h=\{1\}$ for all $h\in H$. Note that $M$ is a proper subgroup of $G$ because $M\leq H\neq G$. We claim that $M$ is malnormal in $G$. To see this, let $y\in G\setminus M$ and suppose that $1\neq z\in M\cap M^y$. Then $z\in M\leq H$ fixes $v_0$ and $z\in M^y\leq H^y=\text{Stab}(y^{-1}H)$  fixes $y^{-1}v_0$. If $y^{-1}v_0=v_0$ then $y\in H$ which is impossible because $M$ is malnormal in $H$. If $y^{-1}v_0\neq v_0$ then $z$ fixes the geodesic from $v_0$ to $y^{-1}v_0$. By property (P), this geodesic has exactly one edge, which is an edge at $v_0$. So, $z\in hCh^{-1}$ or $z\in hDh^{-1}$ for some $h\in H$. But then $z\in M\cap C^{h}$ or $z\in M\cap D^{h}$ for some $h\in H$ contradicting our third hypothesis.
\end{proof}
As a result we have the following.
\begin{corollary}\label{cor: HNN-extension example}
Let $H$ be a nontrivial free group and let $c$ and $d$ be nontrivial elements of $H$ such that $C=\langle c\rangle$ and $D=\langle d\rangle$ are maximal cyclic subgroups of $H$, and no nonzero power of $c$ is conjugate in $H$ to a nonzero power of $d$. Let $\varphi:\langle c \rangle\to \langle d\rangle$ be the isomorphism given by $\varphi(c^n)=d^n$ for every integer $n$. Then, 
$$G=\langle H,t| t^{-1}ct=d \rangle$$
is an MC-group.
\end{corollary}
\begin{proof}
Indeed, the group $H$ is a nontrivial torsion-free group which is a $\CSA$-group (see \cite{BMR}). Moreover, maximal abelian subgroups of $H$ are maximal cyclic subgroups of $H$ and two such subgroups of $H$ either coincide or meet trivially (because $\CSA$-groups are $\CT$-groups). Since $C$ and $D$ are maximal abelian subgroups of $H$, they are malnormal in $H$ and so the first condition of \Cref{thm: HNN extension of MC-groups} holds. A nontrivial element of $C^h\cap D$ has the form $h^{-1}c^ph=d^q$ with $p,q\neq 0$ which is excluded by the hypothesis. Finally, for
$$g\in H\setminus \bigcup_{h\in H}(C^h\cup D^h),$$
let $M=C_H(g)$; that is, $M$ is the maximal abelian subgroup containing $g$. We know that $M$ is malnormal in $H$. If $M\cap C^h\neq\{1\}$ then $M=C^h$ since both are maximal abelian, so $g\in C^h$, a contradiction. The same holds for $D$. The result follows now by applying \Cref{thm: HNN extension of MC-groups}.
\end{proof}
An example of such a group is the following.
\begin{example}\label{ex: HNN-extension of MC-groups example}
 Let $H=F(x,y)$ be the free group of rank 2 and consider the elements $c=x$ and $d=[x,y]$. These elements of $H$ are not proper powers so the cyclic groups $C=\langle x\rangle$ and $D=\langle [x,y]\rangle$ are maximal abelian subgroups of $H$. A power $x^p$ is not conjugate to a power $[x,y]^q$, for any nonzero integers $p$ and $q$, since, under the abelianization homomorphism $F(x,y)\to \mathbb{Z}^2$, the images of $x^p$ and $[x,y]^q$ are $(p,0)$ and $(0,0)$, respectively, and $(p,0)\neq (0,0)$. Thus, by \Cref{cor: HNN-extension example}, 
 $$G=\langle x,y,t| t^{-1}xt=[x,y]\rangle$$
 is an MC-group.
\end{example}
The first two conditions of \Cref{thm: HNN extension of MC-groups} are natural. Indeed, for nonzero integers $m$ and $n$, the Baumslag-Solitar group
$$B(m,n)=\langle c,t| t^{-1}c^mt=c^n \rangle$$
is not an MC-group. To see this, recall first that the element $c$ is of infinite order. Suppose that $c$ lies in a proper malnormal subgroup $M$ of $B(m,n)$. Then $c^n=t^{-1}c^mt\in M^t$, and also $c^n\in M$. But then, $t\in M$ and $B(m,n)=\langle c,t\rangle\leq M$, a contradiction. Of course, the subgroups $C=\langle c^m\rangle$ and $D=\langle c^n\rangle$ of $H=\langle c\rangle$ do not satisfy the first two conditions of \Cref{thm: HNN extension of MC-groups}. 
To see that the third condition of \Cref{thm: HNN extension of MC-groups} is not redundant, we make the following simple observation: 
\begin{proposition}\label{prop: An HNN-extension which is not an MC-group}
 Let $H$ be a group containing a non-identity element $g$ that generates a normal subgroup, $C\neq\{1\}$ and $D$ subgroups of $H$, $\varphi:C\to D$ an isomorphism, and $G$ the HNN-extension 
$$G=\langle H,t| t^{-1}ct=\varphi(c), c\in C \rangle.$$
Then $g$ is not an element of any proper malnormal subgroup of $G$. In particular, $G$ is not an MC-group.
\end{proposition}
\begin{proof}
To see this, let $N=\langle g\rangle$ be the subgroup of $H$ generated by $g$ (which is normal by assumption) and assume that $g$ is contained in a  malnormal subgroup $M$ of $G$. Then $N=\langle g\rangle\leq M$. Accordingly, for each $h\in H\setminus\{1\}$, we have 
$$1\neq g^h\in M\cap M^h.$$
Because $M$ is malnormal in $G$, this forces $h\in M$. That is, $H\leq M$. Since $C$ and $D$ are subgroups of $H$, for each $c\in C\setminus\{1\}$, $c\in M$ and $\varphi(c)=t^{-1}ct\in M$, so 
$$1\neq c\in M\cap M^{t^{-1}}$$
which implies that $t\in M$ as well. But then $G=\langle H,t\rangle\leq M$. This shows that no proper malnormal subgroup of $G$ contains $g$.
\end{proof}
With this observation at hand, we produce a group that is not an MC-group yet it satisfies both the first and the second conditions of \Cref{thm: HNN extension of MC-groups}, thereby showing that the third condition is not redundant:
\begin{example}\label{ex: third condition is not redundant} Let $N=\langle a\rangle\cong\mathbb{Z}_7$ and $F=\langle x\rangle\ast\langle y\rangle\cong \mathbb{Z}_3\ast \mathbb{Z}_3$. Let $\theta :F\to Aut(N)$ be the homomorphism mapping both $x$ and $y$ to the automorphism $a\mapsto a^2$ so that $\theta(x)=\theta(y)$.
Put $H=N\rtimes_{\theta}F$, $C=\langle x\rangle$, $D=\langle y\rangle$, let $\pi:H\to F$ be the projection map, $\varphi:C\to D$ be the isomorphism $x\mapsto y$, and 
$$G=\langle H,t| t^{-1}xt=y\rangle.$$
Note that $H$ has no involutions because if an element $h\in H$ satisfies $h^2=1$, then $\pi(h)^2=1$ in $F$ which implies that $\pi(h)=1$; that is, $h\in N$. The only element $h$ of $N\cong\mathbb{Z}_7$ satisfying $h^2=1$ is $h=1$. 
\par We claim that $C$ is malnormal in $H$. Indeed, every non-identity element of $C$ acts on $N\cong\mathbb Z_7$ as multiplication by $2$ or $4$, hence without nontrivial fixed points. Hence, for $n\in N\setminus\{1\}$ we have $n^{-1}cn=cn'$ with $n'=(c^{-1}n^{-1}c)n\in N\setminus\{1\}$. Now, let $c\in C\setminus \{1\}$ and suppose that there is an $h\in H$ such that $h^{-1}ch\in C$. Write $h=nf$ with $n\in N$ and $f\in F$. Applying $\pi$ yields $f^{-1}cf\in C=\langle x\rangle$. A free factor of a free product is malnormal, so $f\in \langle x\rangle=C$. Now
$$h^{-1}ch=f^{-1}(n^{-1}cn)f=f^{-1}(cn')f=(f^{-1}cf)(f^{-1}n'f)=c''n'',$$
where $c''=f^{-1}cf\in C$ and $n''=f^{-1}n'f\in N$. But we assumed that $h^{-1}ch\in C$ so $n''=1$, and hence, $n'=1$. This implies that $n=1$ and so $h=f\in C$ which shows that $C$ is malnormal in $H$. An identical argument shows that $D$ is also malnormal in $H$.
\par Next, let $h\in H$ and suppose that $z\in C^h\cap D$. Then $\pi(z)\in \langle x\rangle^{\pi(h)}\cap\langle y\rangle$. In a free product, the conjugates of two distinct free factors intersect trivially so $\pi(z)=1$. But the restriction of $\pi$ to $D$ is injective so $z=1$. This shows that, for each $h\in H$, the intersection $C^h\cap D$ is trivial. Thus, Conditions (1) and (2) of \Cref{thm: HNN extension of MC-groups} hold.
\par The group $G$ is, however, not an MC-group by \Cref{prop: An HNN-extension which is not an MC-group} because the element $a$ generates a normal subgroup $N$ of $H$ and $C\neq \{1\}$.
\end{example}
\par Note that the element $a$ is of order 7 so it lies in no conjugate of $C$ or of $D$. A malnormal subgroup $M$ of $H$ containing $a$ would contain $H$ (by the argument in the proof of \Cref{prop: An HNN-extension which is not an MC-group}, using that $\langle a\rangle$ is normal in $H$). But then, $M=H$ meets $C$ nontrivially so no such $M$ exists with $M\cap C^h=\{1\}$ for all $h\in H$. In other words, the third condition of \Cref{thm: HNN extension of MC-groups} fails here.

\par There remains an important question that deserves attention before we bring this section to a close. To formulate it precisely, we first introduce the following natural definition.
\begin{definition}
We call a group $G$ conjugately separated if there is an inductive class of groups $\X$ containing all cyclic groups such that $G$ belongs to $\CSX$ but not to $\X$.
\end{definition}

We proposed MC-groups as a class of groups that generalizes the class of non-abelian $\CSA$-groups. The class of MC-groups is wide enough that it contains all conjugately separated groups. This observation leads naturally to the following question: Is there an MC-group that is not conjugately separated?
\par Because MC-groups are domains, this question has an important consequence to the theory of domains. In \cite{Omar-Shah3}, it is established that the restricted regular wreath product $\mathbb{F}_2\wr\mathbb{F}_2$ is a domain which does not belong to $\CSX$ for any proper variety of groups $\X$ containing all abelian groups. If the answer to the preceding question is affirmative, then a stronger conclusion can be drawn: there would exist domains which are not conjugately separated.

\begin{theorem}\label{thm: An MC-group which is not Conjugately-Separated}
The group $G=(\mathbb{F}_2\times\mathbb{Z}_3)\ast \mathbb{Z}_3 $ is an MC-group which is not conjugately separated. Consequently, $G$ is a domain that is not conjugately separated.
\end{theorem}
\begin{proof}
Put $A=\mathbb{F}_2\times \mathbb{Z}_3$ and $B=\mathbb{Z}_3=\langle b\rangle$. Let $c$ be a generator of the second factor $\mathbb{Z}_3$ of $A$ and put $z=(1,c)\in A$. Then $z\neq 1$ and $z$ is central in $A$. In particular, $C_G(z)=C_A(z)=A$.
\par Note that $A$ has no involution for if $(w,d)\in A$ and $(w,d)^2=1$ then $w^2=1$ in the torsion-free group $\mathbb{F}_2$, so $w=1$, and $d^2=1$ in $\mathbb{Z}_3$ which implies that $d=1$ as well. As both $A$ and $B$ are nontrivial involution-free groups, \Cref{cor: free product is MC} implies that $G=A\ast B$ is an MC-group.
\par Suppose towards a contradiction that $\X$ is an inductive class of groups containing all cyclic groups such that $G$ belongs to $\CSX$ but not to $\X$.
\par The cyclic group $\langle z\rangle$ belongs to $\X$ so there is a maximal $\X$-subgroup $M_0$ of $G$ containing $z$. Note that $M_0$ is malnormal in $G$ as $G$ is a $\CSX$-group. But $z\in M_0$  so the entire centralizer of $z$ in $G$ must be contained in $M_0$:
$$A=C_G(z)\leq M_0.$$
Since $M_0\in \X$ and $\X$ is subgroup closed, it follows that $A\in \X$ and $\mathbb{F}_2\in \X$ since $\mathbb{F}_2\le A$.
\par Fix a non-identity element $w$ of $\mathbb{F}_2$; it has infinite order. Put $K=\langle w,w^b\rangle$; we claim that $K$ is free of rank 2 with free basis $\{w,w^b\}$. Indeed, $w\in A$ and $w^b=b^{-1}wb$ with $b\notin A$ so the subgroup generated by $\langle w\rangle$ and $\langle w^b\rangle$ is their free product by the normal form theorem for free products. Since $\mathbb{F}_2\in \X$ and $\X$ is closed under isomorphisms, it follows that $K\in \X$. Let $M$ be a maximal $\X$-subgroup of $G$ containing $K$ and observe that $M$ is malnormal in $G$. Accordingly, from

$$1\neq w^b\in K\cap K^b\leq M\cap M^b,$$
we conclude that $b\in M$.
\par We have $1\neq w\in M$ so the malnormality of $M$ forces the entire centralizer of $w$ to be in $M$. Now $z$ is central in $A$ and $w\in A$ so $1\neq z\in M$. But then 
$$A=C_G(z)\leq M.$$
We have established that $A\leq M$ and $b\in M$ so 
$$G=\langle A,b\rangle\leq M.$$
As such, $G=M\in \X$ which is a contradiction.
\end{proof}

As a result, if we write $\CSA^*$ for the class of non-abelian $\CSA$-groups, $\mathfrak{CS}$ for the class of conjugately separated groups, $\mathfrak{MC}$ for the class of all MC-groups, and $\mathfrak{D}$ for the class of all (infinite) domains, then the following inclusions are all strict:
$$\CSA^*\subset \mathfrak{CS}\subset \mathfrak{MC}\subset \mathfrak{D}.$$

\section{Partitioned Malnormally Covered Groups}
The class of MC-groups contains all $\CSX$-groups which do not belong to $\X$, where $\X$ here is an inductive class of groups containing all cyclic groups. Some $\CSX$-groups are also $\XT$-groups but some are not (see \cite{Omar-Shah2} and \cite{Omar-Shah4} for examples); the presence of this additional $\XT$-property on some $\CSX$-groups endows such groups with a much richer structure. The set of non-identity elements of a group $G$ that is both $\CSX$ and $\XT$ is partitioned by the generalized centralizers of non-identity elements. The blocks of this partition $C^{\X}_G(g)$, $g\in G\setminus\{1\}$, are conjugation-invariant. This discussion motivates us to introduce the following subclass of the class of MC-groups.

\begin{definition}\label{def: PMC-group}
An MC-group $G$ is a partitioned malnormally covered group, or a PMC-group for short, if there is a set $\mathcal{P}$ of nontrivial proper malnormal subgroups of $G$ such that:
\begin{enumerate}
    \item Every non-identity element of $G$ lies in exactly one member of $\mathcal{P}$. Equivalently, the members of $\mathcal{P}$ cover $G$ and any two distinct members intersect trivially.
    \item If $M \in \mathcal{P}$ and $g \in G$, then $M^g \in \mathcal{P}$.
\end{enumerate}
We call such $\Pa$ a PMC-structure on the PMC-group $G$.
\end{definition}
Note that, by \Cref{thm:mal is an X-subgroup} and \Cref{cor: CSX inside XT for locally-nilpotent}, if we write $\CSX^*$ for the class of all groups in $\CSX$ but not in $\X$, then the class of $\CSX^*$-groups consists entirely of PMC-groups whenever $\X$ is an inductive class of locally nilpotent groups containing all cyclic groups: If $\X$ is an inductive class of locally nilpotent groups containing all cyclic groups and $G\in \CSX\setminus\X$ then $G$ is a PMC-group with a PMC-structure $\mathcal{P}$ being the set of all malnormal closures of non-identity elements of $G$. In particular, non-abelian $\CSA$-groups and many conjugately separated groups fall within the class of PMC-groups; the class of PMC-groups is sufficiently rich which makes its study particularly worthwhile.
\par It is perhaps worth mentioning that the partition on PMC-groups allows us to prove that no such group is finite without invoking Frobenius's theorem; the argument is as follows.
\begin{proposition}\label{prop:There is no finite PMC-Group}
There is no finite PMC-group.
\end{proposition}
\begin{proof}
Suppose that $G$ is a finite PMC-group and let $B_i$ denote its partition blocks (in any PMC-structure on $G$). Counting non-identity elements yields
$$\sum_{i} [G:B_i](|B_i|-1) = |G|-1,$$
where the sum runs over one representative of each conjugacy class of blocks. Note that each $B_i$ is nontrivial and malnormal, hence self-normalizing, so $B_i$ has $[G:N_G(B_i)]=[G:B_i]$ conjugates. All of these are blocks of the PMC-structure, since it is conjugation-invariant, and distinct blocks intersect trivially. Hence the conjugacy class of $B_i$ contains exactly $[G:B_i](|B_i|-1)$ non-identity elements, and these sets for different classes are disjoint. We may rewrite the equation above as $$\sum_{i} (|G|-[G:B_i]) =|G|-1.$$ Each $B_i$ is proper and nontrivial, so $[G:B_i] \geq 2$ and $[G:B_i] \leq |G|/2$. Each term of the sum is therefore at least $|G|/2$. With $k \geq 2$ conjugacy classes of blocks the sum is at least $|G| > |G|-1$. With $k=1$ the equation forces $[G:B_1]=1$. Either way it is a contradiction, so no finite group is a PMC-group.
\end{proof}
This is essentially the argument given in the proof of Theorem 2.1 of \cite{Omar-Shah2} generalized to the setting of PMC-groups. 
\par By \Cref{prop:subgroups of MC Groups}, if $G$ is a PMC-group and $H$ is a subgroup of $G$ containing a nontrivial normal subgroup $N$ of $G$, then $H$ is an MC-group. Furthermore, if $\Pa$ is a set of conjugation-invariant proper malnormal subgroups of $G$ such that every element of $G\setminus\{1\}$ belongs to exactly one member of $\Pa$, then every element of $H\setminus\{1\}$ belongs to exactly one member of 
$$\Pa_H=\{H\cap B: B\in \Pa \text{ and } H\cap B\neq\{1\}\}.$$
As argued in the proof of \Cref{prop:subgroups of MC Groups}, the elements of $\Pa_H$ are proper malnormal subgroups of $H$, and because $\Pa$ is stable under conjugation by elements of $G$, given any $h\in H$, and any $H\cap B\in \Pa_H$, we have $(H\cap B)^h=H\cap B^h$ with $B^h\in \Pa$. This shows that $H$ is a PMC-group with PMC-structure $\Pa_H$. This proves the main claim of the result below. We omit the proofs of the remaining parts because they are essentially the same as the proofs of \Cref{prop:subgroups of MC Groups} and \Cref{cor:finite-index sbgroup of MC}.
\begin{proposition} \label{prop: subgroups of PMC-groups}
Let $G$ be a PMC-group with PMC-structure $\mathcal{P}$, and let $H \leq G$ contain a nontrivial normal subgroup $N$ of $G$. Then $H$ is a PMC-group with PMC-structure $$\Pa_H=\{H \cap B : B \in \mathcal{P}\text{ and } H \cap B \neq 1\}.$$ In particular, every nontrivial normal subgroup of $G$, every nontrivial subnormal subgroup of $G$, and every finite-index subgroup of $G$ is a PMC-group.
\end{proposition}
\par \Cref{thm: amalgamated free product is MC} does not extend to PMC-groups (see \Cref{rem: Amalgamated free product need not be PMC} below). However, the proofs of \Cref{thm: amalgamated free product is MC} and \Cref{lem: centralizers of hyperbolic elements are infinite cyclic} suggest that \Cref{cor: free product is MC} does extend to PMC-groups: 
\begin{theorem}\label{thm:free product is PMC}
Let $A$ and $B$ be nontrivial groups without involutions. The free product $G=A\ast B$ is a PMC-group. A PMC-structure on $G$ is $\Pa=\Pa_1\cup\Pa_2\cup\Pa_3$ where,
\begin{enumerate}
\item $\Pa_1=\{A^x: x\in G\}$,
\item  $\Pa_2=\{B^x:x\in G\}$,
\item $\Pa_3=\{C_G(r):  r\in G\setminus\{1\} \text{ not conjugate into } A \text{ or } B\}$; each member of $\Pa_3$ is an infinite cyclic subgroup of $G$.
\end{enumerate}
\end{theorem}
\begin{proof}
Recall from the proof of \Cref{thm: amalgamated free product is MC} that $A$ and $B$ are proper malnormal subgroups of the MC-group $G$. This implies that if $A^x\neq A^y$ then $A^x\cap A^y=\{1\}$; likewise for $B$. We claim that $A^x\cap B^y=\{1\}$ for all $x,y\in G$. To prove this, it suffices to show that $A\cap B^g=\{1\}$ for all $g\in G$ since $A^x\cap B^y=(A\cap B^{yx^{-1}})^x$. Let $z\in A\cap B^g$. Then $z$ fixes the distinct vertices $A$ and $g^{-1}B$ of the Bass–Serre tree of $G$. If these vertices are adjacent, $z$ lies in an edge stabilizer, which is a conjugate of $\{1\}$, so $z=1$. Otherwise $z$ fixes pointwise the geodesic joining them, which has length at least 2 so $z=1$ by property (P).
\par Recall further from the proof of \Cref{lem: centralizers of hyperbolic elements are infinite cyclic} that if $1\neq h\in G$ is not conjugate into $A$ or $B$ then $C=C_G(h)$ is an infinite cyclic group, say $C=\langle r\rangle\cong\mathbb{Z}$ and $C$ is a proper malnormal subgroup of $G$ (containing $h$). 
\par This shows that the members of $\Pa$ are nontrivial proper malnormal subgroups of $G$ and that every element of $G$ falls inside a member of $\Pa$. Furthermore, $\Pa$ is stable under conjugation as $(A^x)^g=A^{xg}$, $(B^x)^g=B^{xg}$, and $C_G(h)^g=C_G(h^g)$ for every $h\in G\setminus\{1\}$ not conjugate into $A$ or $B$ and in this case $h^g$ is not conjugate into $A$ or $B$.
\par Finally, suppose that a non-identity element $g$ of $G$ lies in two members $M$ and $M'$ of $\Pa$. We showed above that $M=M'$ if both $M$ and $M'$ are members of $\Pa_1\cup \Pa_2$. Note that non-identity elements of members of $\Pa_1\cup \Pa_2$ are conjugates into $A$ or $B$ whereas a non-identity element of a member of $\Pa_3$ is not. This means that it is impossible for one of $M$ and $M'$ to be a member of $\Pa_1\cup \Pa_2$ while the other is a member of $\Pa_3$.

Suppose that $M=C_G(s_1)$ and $M'=C_G(s_2)$. Each of $s_1$ and $s_2$ is not conjugate into $A$ or $B$, so it is hyperbolic. By the proof of \Cref{lem: centralizers of hyperbolic elements are infinite cyclic}, every nontrivial element of $M$ is hyperbolic, so $g$ is hyperbolic. By the second part of \Cref{lem: centralizers of hyperbolic elements are infinite cyclic}, $C_G(g)$ is cyclic, hence abelian. Now $g\in M = C_G(s_1)$ gives $s_1 \in C_G(g)$, and $g \in M' = C_G(s_2)$ gives $s_2 \in C_G(g)$. Since $C_G(g)$ is abelian, $s_2 \in C_G(s_1)=M$ and $s_1\in C_G(s_2)=M'$. As $M$ is abelian and contains $s_1$ and $s_2$, we get $M \leq C_G(s_2) = M'$. Symmetrically, $M' \leq M$. So $M=M'$. This completes the proof.
\end{proof}
The proof of \Cref{thm: An MC-group which is not Conjugately-Separated} shows that the group $G=(\mathbb{F}_2\times \mathbb{Z}_3)\ast\mathbb{Z}_3$ is not conjugately separated. It also shows that $\mathbb{F}_2\times \mathbb{Z}_3$ has no involution. Accordingly, we may conclude from \Cref{thm:free product is PMC} that $G$ is in fact a PMC-group which is not conjugately separated. Therefore, if we write $\mathfrak{PMC}$ for the class of all PMC-groups then the inclusion $\mathfrak{PMC}\subseteq \mathfrak{CS}$ does not hold in general. Of course, for an inductive class $\X$  of locally nilpotent groups containing all cyclic groups we have the inclusions:
$$ \CSX^*\subseteq \mathfrak{PMC}\subseteq \mathfrak{MC}.$$
Our next theorem shows that the inclusion $\mathfrak{CS}\subseteq \mathfrak{PMC}$ fails to hold and that the inclusion $\mathfrak{PMC}\subset \mathfrak{MC}$ is strict. Before proving this, we establish the following.
\begin{lemma}\label{lem: normalizer condition}
Let $G$ be a group and $g$ and $h$ be nontrivial elements of $G$. Put $K_g=N_G(\langle g\rangle)$ and $K_h=N_G(\langle h\rangle)$. If $K_g\cap K_h\neq\{1\}$ and $G=\langle K_g\cup K_h\rangle$ then $G$ is not a PMC-group.
\end{lemma}
\begin{proof}
Suppose for a contradiction that $G$ is a PMC-group and let $\Pa$ be a PMC-structure on $G$; let $M_g$ and $M_h$ be members of $\Pa$ containing $g$ and $h$, respectively. If $x\in K_g$ then $g^x\in \langle g\rangle\leq M_g$ so $g^x\in M_g$. But then, $1\neq g\in M_g\cap M_g^{x^{-1}}$ which forces $x\in M_g$. This shows that $K_g\leq M_g$. A similar argument shows that $K_h\leq M_h$. Take $1\neq y\in K_g\cap K_h$ then $y\in M_g\cap M_h$ which forces $M_g=M_h$. But then $G=\langle K_g\cup K_h\rangle\leq M_g$, contradicting that $M_g$ is a proper subgroup of $G$. 
\end{proof}
\begin{theorem}\label{thm: An MC-group that is not PMC}
Let $$A=\langle a,t| a^7, t^3, t^{-1}at=a^2\rangle\cong \mathbb{Z}_7\rtimes \mathbb{Z}_3$$ and $$B=\langle b,t| b^7,t^3, t^{-1}bt=b^2\rangle\cong \mathbb{Z}_7\rtimes \mathbb{Z}_3;$$
let $C=\langle t\rangle\cong \mathbb{Z}_3$. Then $G=A\ast_CB$ is a conjugately separated (hence MC-) group that is not a PMC-group. Hence, the inclusion $\mathfrak{PMC}\subset\mathfrak{MC}$ is strict and the inclusion $\mathfrak{CS}\subseteq\mathfrak{PMC}$ fails to hold. 
\end{theorem}
\begin{proof}
The groups $A$ and $B$ have order 21, so they are nontrivial and have no involutions. Moreover $C=\langle t\rangle$ is a proper subgroup of each. Note that $A$ is a Frobenius group with kernel $\langle a\rangle$ and complement $C$, so $C$ is malnormal in $A$. Likewise, $C$ is malnormal in $B$. By the proof of \Cref{thm: amalgamated free product is MC}, the stabilizer of every vertex of the Bass–Serre tree of $G$ is a proper malnormal subgroup of $G$, and $G$ acts on the tree with property (P).
\par Let $\X$ be the class of groups all of whose finitely generated subgroups are finite or cyclic. The class $\X$ is closed under isomorphism and subgroups; it is also closed under ascending unions because a finitely generated subgroup of a union of a chain lies in a member of the chain. Accordingly, the class $\X$ is an inductive class containing all cyclic groups and all finite groups.
\par We claim that $G\notin\X$. To see this, note that $a\in A\setminus C$ and $b\in B\setminus C$. By the normal form theorem for amalgams, a product of elements alternately from $A\setminus C$ and $B\setminus C$ is nontrivial. As such, all powers $(ab)^n$, $n\neq0$, are nontrivial, and $ab$ has infinite order, so $H=\langle a,b\rangle$ is an infinite subgroup of $G$. Also, $a$ and $b$ do not commute in $G$ so $H$ is not cyclic. Thus, $H$ is a finitely generated subgroup of $G$ that is neither cyclic nor finite so $H\notin \X$, and accordingly, $G\notin \X$.
\par We now show that $G$ is $\CSX$. To this end, let $M$ be a maximal $\X$-subgroup of $G$ and consider the following cases:
\par \emph{Case 1}. Suppose that $M$ consists of elements of finite order. Every finitely generated subgroup $F$ of $M$ is finite. Because $F$ is finite, $F$ fixes a vertex of the Bass-Serre tree $T$ of the amalgamated free product $G$, and so, $F$ lies in a vertex stabilizer which has order 21. This shows that every finitely generated subgroup of $M$ has order at most 21. But then $M$ itself has order at most 21 otherwise 22 distinct elements of $M$ would generate a subgroup of order at least 22, so $M$ is finite. Therefore, $M$ fixes a vertex $v$ of $T$:
$$M\leq \text{Stab}_G(v).$$
The subgroup $\text{Stab}_G(v)$ is finite (being a conjugate of $A$ or of $B$), hence in $\X$. By maximality, $M=\text{Stab}_G(v)$ and $M$ is malnormal in $G$ by the proof of \Cref{thm: amalgamated free product is MC}.
\par \emph{Case 2}. Suppose $M$ contains an element $g$ of infinite order so that $g$ is hyperbolic. For $y\in M$, the subgroup $\langle g,y\rangle$ is finitely generated, belongs to $\X$, and is infinite, so it is cyclic. This shows that $M\leq C_G(g)$. By \Cref{lem: centralizers of hyperbolic elements are infinite cyclic}, $C_G(g)$ is an infinite cyclic malnormal subgroup, so it lies in $\X$, and $M=C_G(g)$ by maximality.

It follows that $G\in \CSX\setminus \X$; that is, $G$ is conjugately separated, and hence, an MC-group.
\par To see that $G$ is not a PMC-group, note that the subgroup $\langle a\rangle\cong\mathbb{Z}_7$ is normal in $A$ and the subgroup $\langle b\rangle\cong\mathbb{Z}_7$ is normal in $B$. This means that the normalizers of $\langle a\rangle$ and $\langle b\rangle$ in $G$ contain $A$ and $B$, respectively. Moreover, $N_G(\langle a\rangle)\cap N_G(\langle b\rangle)\supseteq A\cap B=C\neq \{1\}$, and $$\langle N_G(\langle a\rangle)\cup N_G(\langle b\rangle)\rangle \supseteq \langle A\cup B\rangle=G.$$
By \Cref{lem: normalizer condition}, $G$ is not a PMC-group.
\end{proof}
It is worth noting that the proof above gives us an example of an inductive class of groups $\X$ containing all cyclic groups for which the inclusion $\CSX\subseteq\XT$ fails to hold. Indeed, the proof above shows that the group $G=A\ast_CB$ in the statement of \Cref{thm: An MC-group that is not PMC} belongs to $\CSX$ and that it is not a PMC-group. If the inclusion $\CSX\subseteq \XT$ holds then $G$ would be a PMC-group with the partition blocks being the maximal $\X$-subgroups of $G$. This is because the maximal $\X$-subgroups of $G$ are conjugation-invariant malnormal subgroups of $G$ and every non-identity element of $G$ belongs to a maximal $\X$-subgroup of $G$ since $\X$ contains all cyclic groups. Of course, two distinct maximal $\X$-subgroups intersect trivially by the $\XT$-property.
\par Moreover, in \Cref{thm: An MC-group that is not PMC}, the subgroup $\langle a\rangle$ is its own centralizer, so it is a maximal abelian subgroup of $G$, and $t$ normalizes it so it is not malnormal. This shows that the inclusion $\CSA^*\subset \mathfrak{CS}$ is strict. We record these observations as a corollary.
\begin{corollary}\label{cor: CSX does not imply XT}
Let $\X$ be the class of all groups whose finitely generated subgroups are finite or cyclic. The class $\X$ is an inductive class for which the inclusion $\CSX\subseteq\XT$ fails to hold. Furthermore, the inclusion $\CSA^*\subset \mathfrak{CS}$ is strict.   
\end{corollary}
Another consequence of \Cref{thm: An MC-group that is not PMC} that is worth recording is the following.
\begin{remark}\label{rem: Amalgamated free product need not be PMC}
   \Cref{thm: amalgamated free product is MC} does not extend to PMC-groups. The groups $A$, $B$ and $C$ of \Cref{thm: An MC-group that is not PMC} satisfy its hypotheses, as verified in the proof, but $G$ is not a PMC-group.
\end{remark}
The relations among the classes studied in this paper are summarized in Figure~\ref{fig:classes} below.
The region of $\mathfrak{MC}$ outside $\mathfrak{CS}\cup \mathfrak{PMC}$ is not empty.
\begin{theorem}\label{thm: an MC-group that is neither CS nor PMC}
There exists an MC-group which is neither conjugately separated nor a PMC-group.
\end{theorem}
\begin{proof}
To see this, let $F=\langle x\rangle\ast \langle s_1,s_2\rangle \cong \mathbb{Z}_3\ast \mathbb{F}_2$ and $N=\langle a\rangle\cong\mathbb{Z}_7$. Let $F$ act on $N$ by $x\mapsto (a\mapsto a^2)$ and $s_1,s_2\mapsto \text{id}_N$; put $H=N\rtimes F$. Let $B=\langle b\rangle\rtimes\langle t\rangle\cong\mathbb{Z}_7\rtimes\mathbb{Z}_3$, with $t^{-1}bt=b^2$, and $C=\langle x\rangle\cong\langle t\rangle\cong \mathbb{Z}_3$.
Put $$G=H\ast _CB.$$
\par Note that $B$ is a Frobenius group with kernel $\mathbb{Z}_7$ and complement $C\cong\langle t\rangle$ so $C$ is a (proper) malnormal subgroup of $B$. Of course, $B$ has no involutions because it is of odd order. An argument similar to the one in \Cref{ex: third condition is not redundant} shows that the group $H$ has no involutions and that the (proper) subgroup $C$ of $H$ is malnormal. By \Cref{thm: amalgamated free product is MC}, $G$ is an MC-group.
\par Suppose that there is an inductive class of groups $\X$ containing all cyclic groups for which $G\in \CSX\setminus \X$. As $\langle a\rangle \in \X$, there exists a maximal $\X$-subgroup $M_0$ of $G$ containing $a$ so $C_G(a)\leq M_0$; such subgroup $M_0$ has to be proper because $G\notin\X$. Since $s_1$ and $s_2$ act trivially on $N$ they must belong to $C_G(a)$ so $L=\langle s_1,s_2\rangle\leq M_0$ which implies that $\mathbb{F}_2\cong L\in \X$. Now, take $b\in B\setminus C$ and set $K=\langle s_1,s_1^b\rangle$. Note that $K$ is free on $\{s_1,s_1^b\}$ since $s_1^k\in H\setminus C$ for $k\neq 0$ and $b_1^{\pm}\in B\setminus C$. Accordingly, $K\cong \mathbb{F}_2$ and $K\in \X$. Let $M$ be a maximal $\X$-subgroup of $G$ such that $K\leq M$. Note that $M$ is a proper subgroup of $G$ (because $G\notin \X$) that is malnormal (because $G$ is $\CSX$). Now,
$$1\neq s_1^b\in K\cap K^b\subseteq M\cap M^b$$
so $b\in M$. Also, $a$ commutes with $s_1\in M$ so $a\in C_G(s_1)\leq M$. If $h\in H\setminus M$ then, by normality of $\langle a\rangle$ in $H$, $1\neq a^h\in \langle a\rangle\leq M$ and $a^h\in M^h$ which yields the contradiction that $h\in M$. This shows that $H\leq M$. The same argument with $\langle b\rangle\unlhd B$ gives $B\leq M$. Therefore, $G=\langle H,B\rangle\leq M$, contradicting that $M$ is a proper subgroup of $G$.
\par Finally, since $\langle a\rangle\unlhd H$ and $\langle b\rangle\unlhd B$, we have $N_G(\langle a\rangle)\supseteq H$ and $N_G(\langle b\rangle )\supseteq B$. Moreover, $$N_G(\langle a\rangle)\cap N_G(\langle b\rangle )\supseteq H\cap B\supseteq C\neq\{1\}$$
and $G=\langle N_G(\langle a\rangle )\cup N_G(\langle b\rangle )\rangle$. By \Cref{lem: normalizer condition}, $G$ is not a PMC-group.
\end{proof}
\begin{figure}[ht]
\centering
\begin{tikzpicture}[
  scale=1.0,
  reg/.style={thick},
  lab/.style={font=\small},
  ex/.style={font=\scriptsize,align=center},
  dot/.style={circle,fill,inner sep=1.3pt}
]
\draw[reg,fill=gray!8]  (0,0)    ellipse (6.4 and 4.4);
\draw[reg,fill=gray!18] (0,-0.3) ellipse (5.3 and 3.4);
\node[lab] at (-3.3,3.3) {$\mathfrak D$};
\node[lab] at (-4.4,0.7) {$\mathfrak{MC}$};
\begin{scope}
  \clip (-1.4,0.7) circle (2.1);
  \fill[red!10] (1.4,0.7) circle (2.1);
\end{scope}
\draw[reg,fill=blue!10,fill opacity=0.8] (-1.4,0.7) circle (2.1);
\draw[reg,fill=red!10,fill opacity=0.8]  (1.4,0.7)  circle (2.1);
\draw[reg] (-1.4,0.7) circle (2.1);
\draw[reg] (1.4,0.7)  circle (2.1);
\node[lab] at (-1.9,2.35) {$\mathfrak{CS}$};
\node[lab] at (1.9,2.35)  {$\mathfrak{PMC}$};
\draw[reg,fill=white] (0,0.7) ellipse (0.75 and 0.6);
\node[lab] at (0,1.05) {CSA$^*$};
\node[dot] at (0,0.55) {};
\node[ex,right=1pt] at (0.05,0.55) {$\mathbb F_2$};
\node[dot] at (0,3.85) {};
\node[ex,below=1pt] at (0,3.85) {$\mathbb F_2\wr\mathbb F_2$ (Example 2.1)};
\node[dot] at (-2.1,1.6) {};
\node[ex,below=1pt] at (-2.1,1.6) {$A\ast_C B$\\ $A\cong B\cong\mathbb Z_7\rtimes\mathbb Z_3$\\ $C\cong\mathbb Z_3$\\ (Thm.\ 3.2)};
\node[dot] at (2.1,1.6) {};
\node[ex,below=1pt] at (2.1,1.6) {$(\mathbb F_2\times\mathbb Z_3)\ast\mathbb Z_3$\\ (Thms.\ 2.9, 3.1)};
\node[dot] at (0,-2.0) {};
\node[ex,below=1pt] at (0,-2.0) {$H\ast_C B$, $H=\mathbb Z_7\rtimes(\mathbb Z_3\ast\mathbb F_2)$,\\ $B\cong\mathbb Z_7\rtimes\mathbb Z_3$, $C\cong\mathbb Z_3$ (Thm.\ 3.3)};
\end{tikzpicture}
\caption{Relations among the classes of non-abelian $\CSA$-groups ($\CSA^*$), conjugately separated groups ($\mathfrak{CS}$), PMC-groups ($\mathfrak{PMC}$), MC-groups ($\mathfrak{MC}$) and domains ($\mathfrak D$). The classes $\mathfrak{CS}$ and $\mathfrak{PMC}$ are incomparable, and each is properly contained in $\mathfrak{MC}$, which is not contained in $\mathfrak{CS}\cup\mathfrak{PMC}$ (\Cref{thm: an MC-group that is neither CS nor PMC}); the inclusion $\mathfrak{MC}\subset\mathfrak D$ is proper by \Cref{ex:A wreath product domain which is not MC}. The class $\CSA^*$ lies in $\mathfrak{CS}\cap\mathfrak{PMC}$. A dot marks an example group in the region where it is placed.}
\end{figure}
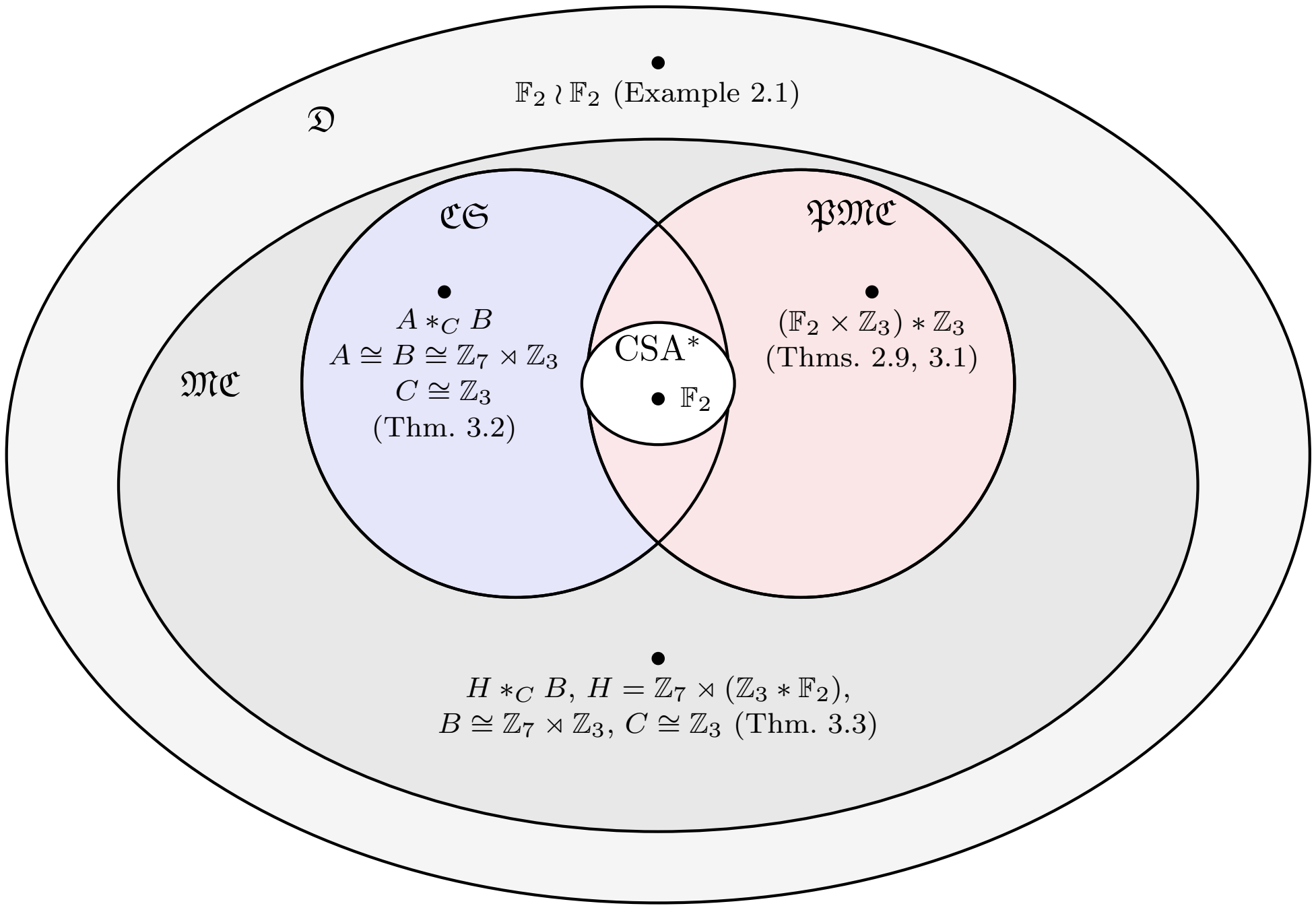\label{fig:classes}

\FloatBarrier
 \section*{AI Declaration}

The use of AI was limited to generating the three figures in this paper.


\begin{thebibliography}{99}


\bibitem{BMR} Baumslag G., Myasnikov A.,  Remeslennikov V.
{\it Algebraic geometry over groups: I. Algebraic sets and ideal theory}. J.  Algebra, {\bf 219}(1), 1999, pp. 16-79.

\bibitem{Champ}
Champetier C., Guirardel V.  {\it Limit groups as limits of free groups}. Israel J. of Mathematics, {\bf 146}, 2005, pp. 1-75.

\bibitem{DMR}
Daniyarova E., Myasnikov A., Remeslennikov V. {\it Algebraic geometry over algebraic structures IV: Equational domains and codomains}. Algebra and Logic,  2011, {\bf 49}(6), pp. 483-508.


\bibitem{Dicks}
Dicks W., Dunwoody M. J. {\it Groups acting on graphs}. Cambridge University Press, 1989.





\bibitem{Isaacs} Isaacs I. M. {\it Finite Group Theory}. Graduate Studies in Mathematics, {\bf 92}, American Mathematical Society, Providence, RI, 2008.





\bibitem{Omar-Shah2}
Al-Raisi O., Shahryari M. {\it  On $\X$-transitive groups and malnormality of $\X$-subgroups}. Communications in Algebra, 2026, doi.org/10.1080/00927872.2026.2743634, pp. 1-18.

\bibitem{Omar-Shah3}
Al-Raisi O., Shahryari M. {\it Frobenius groups, equational domains, and $\XT$-groups}.  2026, preprint, https://arxiv.org/2610.32643.

\bibitem{Omar-Shah4}
Al-Raisi O., Shahryari M. {\it $\mathrm{CS}\mathfrak{X}$-groups and free constructions}.  2026, preprint, https://arxiv.org/abs/2610.17954.

\bibitem{Omar-Shah5}
Al-Raisi O., Shahryari M. {\it On varieties for which conjugate separability of
$\X$-subgroups implies $\X$-transitivity}. International Journal of
Group Theory, to appear, 2027.

\bibitem{Sanov} Sanov I. N. {\it Solution of Burnside's problem for exponent 4}. Leningrad State Univ. Annals (Uchenye Zapiski), Math. Ser., 1940, {\bf 10}, pp. 166-170.


\bibitem{Serre}
Serre J. P. {\it Trees}. Springer-Verlag, 1980.


\bibitem{Shah}
Shahryari M. {\it On conjugate separability of nilpotent subgroups}. Journal of Group Theory, {\bf 27}(6), 2024, pp. 1171-1185.



\end{thebibliography}
\end{document}